\documentclass[11pt]{amsart}
\usepackage[margin=1in]{geometry}
\usepackage[T1]{fontenc}
\usepackage{lmodern}

\newtheorem{theorem}{Theorem}[section]
\newtheorem{lemma}[theorem]{Lemma}
\theoremstyle{definition}

\newtheorem{example}[theorem]{Example}
\newtheorem{proposition}[theorem]{Proposition}
\theoremstyle{remark}

\numberwithin{equation}{section}
\renewcommand{\arraystretch}{1.2}
\allowdisplaybreaks[1]
\usepackage{amssymb,booktabs,needspace}
\usepackage{tikz}
\usetikzlibrary{calc,arrows,arrows.meta,positioning,shapes.geometric}
\definecolor{ocean}{RGB}{15,106,108}
\definecolor{rust}{RGB}{152,72,40}
\definecolor{soft}{RGB}{231,241,241}
\definecolor{ink}{RGB}{27,57,84}
\usepackage[unicode,hidelinks,bookmarksnumbered=true,bookmarksopen=true,
  bookmarksopenlevel=1]{hyperref}

\newcommand{\R}{\mathbb R}

\newcommand{\PP}{\mathbb P}
\newcommand{\Z}{\mathbb Z}
\newcommand{\V}{\mathcal V}
\newcommand{\dd}{\mathrm d}
\newcommand{\ii}{\mathrm i}
\newcommand{\norm}[1]{\lVert #1\rVert}

\makeatletter
\renewcommand{\@bibtitlestyle}{\section{\refname}}
\makeatother

\hypersetup{
  pdftitle={A polynomial bound for the zeros of Abelian integrals},
  pdfauthor={Guangfeng Dong, Changjian Liu, Yangjian Sun},
  pdfsubject={MSC 2020. Primary 34C08. Secondary 34C07, 30C15, 32S40},
  pdfkeywords={Abelian integrals, infinitesimal Hilbert sixteenth problem,
    polynomial Hamiltonians, zero estimates, monodromy, Hodge metric}
}

\begin{document}

\title[Zeros of Abelian integrals]{A polynomial bound for the zeros of Abelian integrals}

\author[G. Dong]{Guangfeng Dong}
\address{School of Mathematics, Jinan University, Guangzhou 510632, China}
\email{donggf@jnu.edu.cn}

\author{Changjian Liu}
\address{School of Mathematics(Zhuhai), Sun Yat-Sen University, Zhuhai 519082,  China}
\email{liuchangj@mail.sysu.edu.cn}

\author{Yangjian Sun}
\address{ School of Mathematics and Physics, Shangrao Normal College, Shangrao 334001,  China}
\email{syj1508556017@163.com}


\begin{abstract}

We consider the total number of isolated zeros of a polynomial
Abelian integral, counted with multiplicities over all regular
real ovals of a polynomial Hamiltonian $H$.
For $\deg H\leq n+1$ and polynomial one-forms of degree at most
$n$, Binyamini, Novikov and Yakovenko (2010) obtained the first
explicit uniform upper bound for this number, doubly exponential
in $n$.
In the present paper we show that a polynomial upper bound with
leading term $3n^{12}$ suffices, even when the degree of the form
is allowed to be as large as $2n$.
More generally, for polynomial one-forms of arbitrary degree $N$,
we obtain the upper bound
\[
  13n^{12}+18n^9\max\{N-n,0\},\qquad n\geq 2,
\]
uniformly in the coefficients of both the Hamiltonian and the form.
\end{abstract}

\maketitle

\section{Introduction}\label{intro:section}

Consider an annulus filled by periodic trajectories of a polynomial Hamiltonian vector field in the plane. Under a small polynomial perturbation most of these trajectories may disappear. To find the ovals from which isolated periodic trajectories can bifurcate, one computes the change in the value of the Hamiltonian after one turn. To first order in the perturbation parameter this change is an integral of a polynomial one-form over the unperturbed oval. A simple zero of the integral corresponds to a unique hyperbolic limit cycle of the perturbed field.

How many zeros can there be if only the degrees of the Hamiltonian and the perturbing form are prescribed? In the infinitesimal Hilbert sixteenth problem one counts the isolated zeros with their multiplicities, adding the contributions of \emph{all} the period annuli of the same Hamiltonian. We prove that this sum is bounded by a polynomial in the two degrees.

\Needspace{7\baselineskip}\subsection{Earlier results}

The first variation described above is the classical Poincar\'e--Pontryagin integral \cite{BNY10,Pon}. Ilyashenko \cite{Ily69} drew attention to the problem of counting its zeros in connection with Hilbert's sixteenth problem \cite{Hil}. For a historical account we refer to \cite{Ily02}. Two familiar restrictions on this interpretation are worth recalling. On an annulus where the integral vanishes identically, the first variation alone cannot decide which ovals persist. Bifurcations from singular level curves, in particular from separatrix polygons, constitute a separate problem.

\paragraph*{\textit{Finiteness and effective bounds.}}
Khovanskii and Varchenko \cite{Kho84,Var84} proved in 1984 that for any two prescribed degrees the supremum in question is finite. The problem of estimating it proved considerably more difficult. Consider, for instance, a fixed generic Hamiltonian and allow only the degree of the form to grow. The first estimate of Ilyashenko and Yakovenko \cite{IY95} was double exponential in this degree on a compact interval of regular values. Novikov and Yakovenko \cite[Theorem~1]{NY95} subsequently obtained an exponential bound, still with a constant depending on the Hamiltonian.

The situation changes substantially if one can exploit the geometry of the particular curves at hand. For instance, in his study of elliptic integrals Petrov \cite{Pet90} estimated the increment of the argument of a quotient of two periods by counting the zeros of its imaginary part on a cut. For separable Hamiltonians and suitable families of forms, Grau, Ma\~nosas and Villadelprat \cite{GMV} obtained a sufficient condition for the extended complete Chebyshev property directly in terms of the integrands. Even for integrals of the first kind on curves of genus two, the choice of the family of ovals matters \cite{GI04}. In a different direction, Gavrilov \cite[Theorem~1]{Gav01} proved that if a real cubic Hamiltonian has four distinct critical values and its vector field has a center, then every quadratic field sufficiently close to this field has at most two limit cycles.

Two other questions admit a useful algebraic treatment. One may ask how to represent a period of a form of high degree in terms of periods of forms of lower degrees, or how large the order of a single zero can be. For the first question we refer to Gavrilov's work on the Petrov module \cite{Gav98,Gav99}, and for the second to the multiplicity estimates of Marde\v{s}i\'c \cite{Mar91} and Moura \cite{Mou04}. In the exceptional case of a primitive polynomial with trivial global monodromy and positive first Betti number of the generic fiber, the periods themselves are polynomials \cite[Theorem~1(1)]{MR26}. In general one still has to estimate the number of distinct levels at which a branch of a multivalued function vanishes.

\paragraph*{\textit{Uniformity in the Hamiltonian.}}
A natural way to study this multivalued function is to write down a system of linear differential equations satisfied by the periods. For $H=y^2+U(x)$, Novikov and Yakovenko \cite[Theorem~1]{NY99} announced an effective bound under the assumption that all critical values of $U$ are real. Explicit constructions of Picard--Fuchs systems are available in considerable generality \cite{NY01,Yak02}. The difficulty is that a bound expressed in terms of the coefficients and singular points of such a system may become arbitrarily large while both degrees remain fixed. Thus the power estimate for Fuchsian systems with real residue spectra in \cite[Theorem~1.5]{BY09} involves, among other quantities, the reciprocals of the distances between poles. The restricted estimates of Glutsyuk and Ilyashenko \cite{GI07} illustrate the roles of two distinct separation conditions, one on the critical values and the other on the linear factors of the highest homogeneous part of $H$.

By considering the Gauss--Manin connection over the entire parameter space, Binyamini, Novikov and Yakovenko \cite[Theorem~2]{BNY10} obtained an explicit uniform bound. For Hamiltonians of degree at most $n+1$ and forms of degree at most $n$ their bound is
\[
                         2^{2^{\operatorname{Poly}(n)}},
       \qquad \operatorname{Poly}(n)=O(n^{61}).
\]
As the authors point out in \cite[Remark~2]{BNY10}, improving the exponent in the innermost expression would still leave the question of the two exponentials open.

If the degree $N$ of the form is allowed to grow independently, a further distinction is in order. The Petrov--Khovanskii theorem already implies a bound linear in $N$ for fixed $n$, uniformly in $H$ \cite[Theorem~6.26]{Zol06}, see also \cite[formula~(7)]{BNY10}. Binyamini and Dor \cite{BD12} made this estimate effective, with iterated exponentials in $n$. Thus the question for arbitrary degrees is whether one can take \emph{both} coefficients of a linear majorant in $N$ to be polynomial in $n$.

\paragraph*{\textit{Lower bounds.}}
For odd $n$, Li, Li, Llibre and Zhang \cite[p.~444]{LLLZ} realized $(n+1)(n+3)/8-1$ zeros on a single annulus of $H=y^2/2+x^{n+1}/(n+1)$ with forms of degree at most $n$. In a recent preprint Qin and Sun \cite[Section~6.3]{QS26} report a lower bound of order $n^2(\log n)^2$ by producing simple zeros simultaneously on several annuli of a Hamiltonian constructed from Chebyshev polynomials. In comparing such examples with lower bounds for the full Hilbert problem \cite{IS,Lund}, one must keep track of the time parametrization. In Lundberg's construction \cite[formula~(3)]{Lund}, multiplication of the unperturbed field by a positive polynomial $V$ leaves the ovals unchanged, whereas the first variation now involves the weighted integral $\oint\omega/V$.

\Needspace{8\baselineskip}\subsection{The count and the main theorem}

More precisely, we consider the perturbed Hamiltonian system
\begin{equation}\label{eq:sys}
 \dot x=-H_y+\varepsilon P,\qquad
 \dot y= H_x+\varepsilon Q,\qquad \omega=P\,\dd y-Q\,\dd x ,
\end{equation}
with $H,P,Q\in\R[x,y]$, $\deg H\le n+1$ and $\deg\omega:=\max(\deg P,\deg Q)\le N$. A \emph{regular oval} at a real height $t$ is a compact connected component $\gamma$ of the level curve $H=t$ on which $\dd H$ is nowhere zero. We denote the set of these ovals by $\mathcal O_t$ and orient them by the unperturbed flow.

In a neighborhood of $\gamma$ the flow of $\nabla H/|\nabla H|^2$ increases the value of $H$ at unit speed. It therefore singles out a family of nearby ovals $\gamma(h)$, and the Abelian integral
\[
 I_\gamma(h)=\oint_{\gamma(h)}\omega
\]
is a real analytic germ at $t$, even if a different component of the level contains a critical point.

For a nonzero germ we write $\mathfrak z(t,\gamma)$ for its order at $t$. An identically vanishing germ contributes zero by convention. Following \cite[formula~(5)]{BNY10}, we write
\begin{equation}\label{eq:count}
 Z(H,\omega)=\sum_{t\in\R}\ \sum_{\gamma\in\mathcal O_t}\mathfrak z(t,\gamma),
 \qquad A(n,N)=\sup_{H,\omega} Z(H,\omega).
\end{equation}
Here the sum is understood as the supremum of its finite subsums and the supremum on the right is taken subject to the degree restrictions imposed on \eqref{eq:sys}. In particular, two distinct ovals at the same height count separately even if the corresponding germs coincide.

\Needspace{11\baselineskip}\begin{theorem}\label{thm:main}
For integers $n\ge2$ and $N\ge0$,
\begin{equation}\label{eq:joint}
 A(n,N)\le\mathcal B_s(n)<13n^{12}+18n^9\max\{N-n,0\},
\end{equation}
where $\mathcal B_s(n)$ is specified in \eqref{eq:sharp}. Throughout the range $N\le2n$ one has
\[
 A(n,N)\le\mathcal B_0(n)<13n^{12},\qquad
 \mathcal B_0(n)=3n^{12}+2n^{11}+O(n^{10}).
\]
For $n=1$ the exact value is $A(1,N)=\max\{0,\lfloor(N-1)/2\rfloor\}$.
\end{theorem}

The parameters in the sharper bound are
\begin{equation}\label{eq:params}
 \begin{gathered}
 d=n+1,\qquad D=n^2,\qquad m=2g=n(n-1),\\
 s=\max\left\{0,\left\lfloor\frac{N+1}{d}\right\rfloor-1\right\},\qquad q=s+2 .
 \end{gathered}
\end{equation}
For a Hamiltonian in general position, $D$ is the number of finite critical values and $m$ is the rank of the first homology of a compactified regular fiber. The integer $q$ is chosen so that after $q$ differentiations the periods about the punctures at infinity vanish. In terms of the auxiliary quantities
\begin{equation}\label{eq:const}
\begin{gathered}
 C_s=(6D-2)m^2+4Dm+3(m+1)+(8Dm+3)s,\\
 b_0=C_s+37nm(m+s),\qquad b_1=C_s+22nm(m+s),\qquad
 P_s=(b_0-1)/2 ,
\end{gathered}
\end{equation}
the respective contributions of disks and annuli to the bound are displayed in the formula
\begin{equation}\label{eq:sharp}
 \mathcal B_s(n)=(g+1)\big[(13D-8)P_s+(D^2+11D-6)(b_1+1)\big].
\end{equation}

Since $\max\{N-n,0\}\le N$, \eqref{eq:joint} supplies a linear majorant in $N$ with slope $18n^9$ and constant term $13n^{12}$. 
We make no claim of optimality for the exponent twelve.

\Needspace{8\baselineskip}\subsection{Outline of the proof}\label{sec:outline}

Suppose that two critical values lie at distance $\epsilon$ from one another and at distance at least one from all the others. Starting at scale $\epsilon$, we have to double the radius about $\log_2(1/\epsilon)$ times to reach scale one. Even a uniform estimate for the number of zeros on each of the resulting annuli would therefore be insufficient. Since $\epsilon$ may be arbitrarily small, we must estimate the number of zeros in the intervening annulus in a way which is independent of its width.

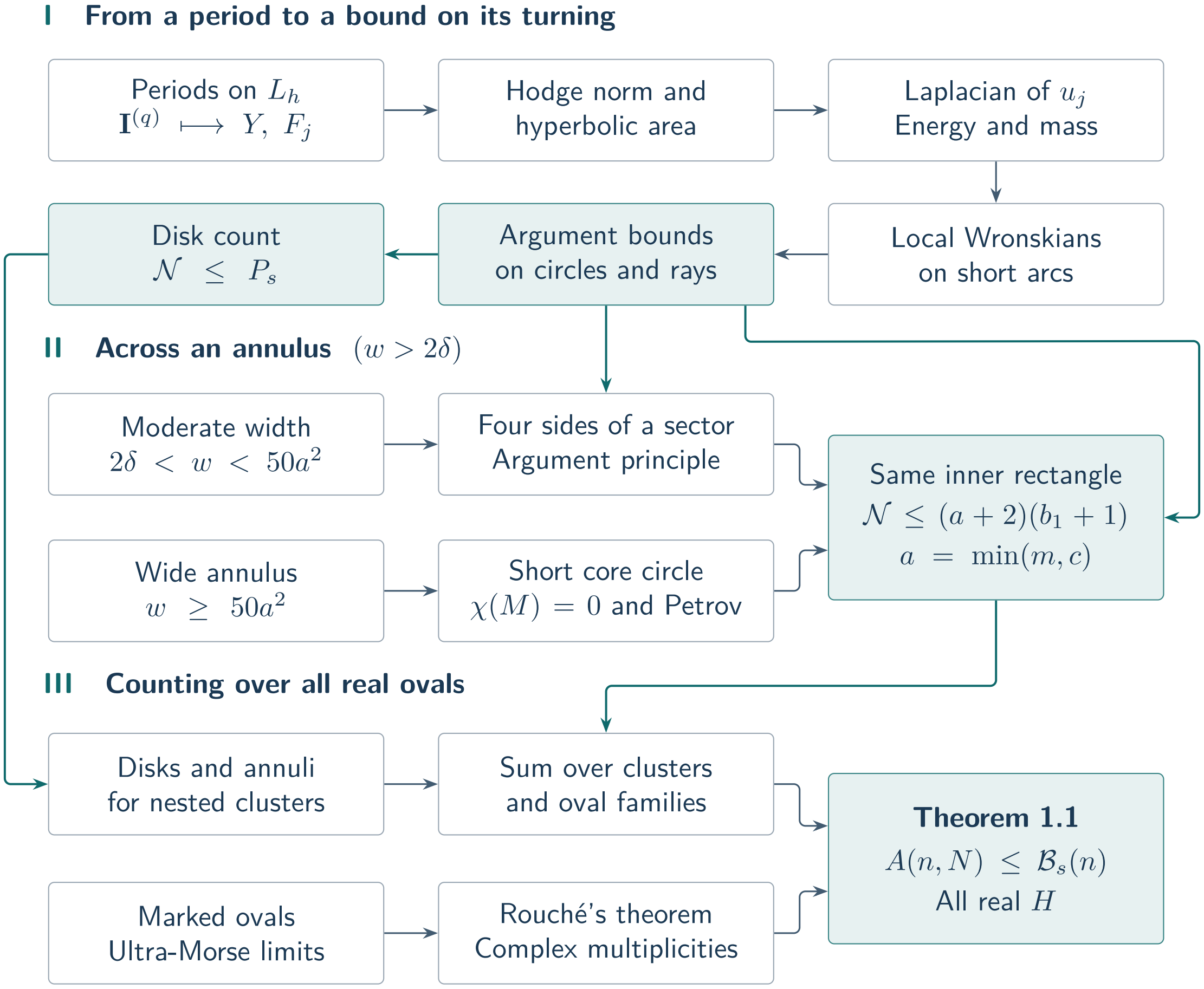
\begin{figure}[!htbp]
\centering

\begin{tikzpicture}[
 x=1cm,y=1cm,
 item/.style={draw=ink!44,fill=white,rounded corners=2pt,minimum height=1.24cm,
   text width=3.95cm,align=center,inner xsep=2pt,inner ysep=3pt,
   text=ink,font=\sffamily\small},
 key/.style={item,draw=ocean!82,fill=soft,text=ink},
 route/.style={-{Stealth[length=1.85mm,width=1.36mm]},draw=ink!83,line width=.58pt,rounded corners=2pt},
 go/.style={route,draw=ocean,line width=.75pt},
 tag/.style={font=\sffamily\bfseries\small,anchor=west,inner sep=0pt,text=ink}]
\node[tag] at (.65,0) {\textcolor{ocean}{I}\quad From a period to a bound on its turning};
\node[item] (per) at (2.77,-1.13) {Periods on $L_h$\\$\mathbf I^{(q)}\longmapsto Y,\ F_j$};
\node[item] (met) at (7.53,-1.13) {Hodge norm and\\hyperbolic area};
\node[item] (lap) at (12.29,-1.13) {Laplacian of $u_j$\\Energy and mass};
\draw[route] (per)--(met);
\draw[route] (met)--(lap);
\node[key] (disk) at (2.77,-2.89) {Disk count\\$\mathcal N\le P_s$};
\node[key] (arg) at (7.53,-2.89) {Argument bounds\\on circles and rays};
\node[item] (wr) at (12.29,-2.89) {Local Wronskians\\on short arcs};
\draw[route] (lap)--(wr);
\draw[route] (wr)--(arg);
\draw[go] (arg)--(disk);
\node[tag] at (.65,-4.06) {\textcolor{ocean}{II}\quad Across an annulus \ $(w>2\delta)$};
\node[item] (moderate) at (2.77,-5.21) {Moderate width\\$2\delta<w<50a^2$};
\node[item] (sec) at (7.53,-5.21) {Four sides of a sector\\Argument principle};
\node[item] (wide) at (2.77,-7.00) {Wide annulus\\$w\ge50a^2$};
\node[item] (pet) at (7.53,-7.00) {Short core circle\\$\chi(M)=0$ and Petrov};
\node[key,minimum height=2.01cm] (ann) at (12.29,-6.105)
 {Same inner rectangle\\[2pt]$\mathcal N\le(a+2)(b_1+1)$\\[2pt]$a=\min(m,c)$};
\draw[route] (moderate)--(sec);
\draw[route] (wide)--(pet);
\draw[go] (arg.south)--(sec.north);
\draw[go] ([xshift=17mm]arg.south) -- ++(0,-.44) -- (14.77,-3.95) |- (ann.east);
\draw[route] (sec.east)--++(.31,0) |- ([yshift=4mm]ann.west);
\draw[route] (pet.east)--++(.31,0) |- ([yshift=-4mm]ann.west);
\node[tag] at (.65,-8.16) {\textcolor{ocean}{III}\quad Counting over all real ovals};
\node[item] (tree) at (2.77,-9.36) {Disks and annuli\\for nested clusters};
\node[item] (sum) at (7.53,-9.36) {Sum over clusters\\and oval families};
\node[item] (approx) at (2.77,-11.18) {Marked ovals\\Ultra-Morse limits};
\node[item] (rou) at (7.53,-11.18) {Rouch\'e's theorem\\Complex multiplicities};
\node[key,minimum height=2.08cm] (res) at (12.29,-10.27)
 {\textbf{Theorem~\ref{thm:main}}\\[3pt]$A(n,N)\le\mathcal B_s(n)$\\[2pt]All real $H$};
\draw[go] (disk.west)--(.19,-2.89) |- (tree.west);
\draw[go] (ann.south)--(12.29,-8.16) -| (sum.north);
\draw[route] (tree)--(sum);
\draw[route] (approx)--(rou);
\draw[route] (sum.east)--++(.31,0) |- ([yshift=4mm]res.west);
\draw[route] (rou.east)--++(.31,0) |- ([yshift=-4mm]res.west);
\end{tikzpicture}

\caption{The three steps. The disk estimate enters the final count directly. The circular estimates are used in both annular arguments. Here $\mathcal N$ counts zeros with multiplicity, $w$ is logarithmic width and $c$ counts the critical values in the hole. The polynomial $\chi$ annihilates the action $M$ of one turn on periods.}\label{fig:roadmap}
\end{figure}

The application of Petrov's argument near a Fuchsian singularity goes back to Roitman and Yakovenko \cite{RY96}, as explained in \cite[p.~251]{BNY10}. In the construction of \cite[Section~4]{BNY10}, annuli separate clusters of singularities. We shall keep track of the number of critical values surrounded by each annulus. To explain how it enters the proof we first suppose that $H$ is in general position (ultra-Morse in the terminology of Section~\ref{prep:common}). Figure~\ref{fig:roadmap} indicates how the three parts of the argument fit together.

\paragraph*{\textit{Step I. From periods to variation of argument.}}
The argument principle requires an estimate for the variation of the argument of a \emph{single} period. Estimates for the members of a basis alone would be of little use here, as the terms in a linear combination may nearly cancel. We first differentiate $q$ times to remove the contribution of the punctures at infinity. Once we are dealing with periods on the compact curve, successive divisions and differentiations reduce the question to one about Wronskians.

For each order we consider all the Wronskian minors together as the coordinates of one exterior product. The logarithm of its Hodge norm is single-valued even though the individual minors need not be. Its Laplacian enters the argument twice. It controls the motion of the line spanned by the product, hence the number of times we have to change the basis along a contour. It also determines a term in the angular differential common to all the choices of basis. We estimate this term once on the whole contour. Section~\ref{step:one} concludes with a count in a disk and estimates along circles and radii.

\paragraph*{\textit{Step II. Across an annulus of arbitrary width.}}
The estimate along a radius deteriorates as the logarithmic width $w$ increases. Yet the very same increase in $w$ makes the middle circle short in the hyperbolic metric. Transport around this circle distorts the Hodge norm by so little that, for $w$ sufficiently large, the integrality of the monodromy forces its eigenvalues to be roots of unity.

If the hole contains $c$ critical values, only a subspace of dimension at most $c$ is needed to contain the image of the variation. In Section~\ref{step:two} we use this fact both to determine how wide the annulus has to be and to construct an annihilating polynomial of degree $1+\min\{m,c\}$. Each factor permits one comparison of the values on the two banks of a cut by the method of Petrov. For the complementary range of widths the direct estimate on a sector suffices. Both arguments count complex zeros, with multiplicities, in a prescribed neighborhood of the real segment in question.

\paragraph*{\textit{Step III. From local counts to arbitrary Hamiltonians.}}
A multiple real zero may disappear from the real axis under an arbitrarily small real perturbation. We therefore mark finitely many ovals of the given Hamiltonian and follow the zeros in small \emph{complex} disks as we approximate it by ultra-Morse polynomials. The order of the choices in Section~\ref{step:three} is important. We use the limiting positions of the critical values to choose the covering, fit the small disks into it and only then fix a sufficiently close approximant. Rouch\'e's theorem preserves the total multiplicity in each disk.

The annuli correspond to nested or disjoint clusters. Summing their sizes over the resulting tree, we need at most $O(n^4)$ comparisons if we follow one branch on each annulus. For $N\le2n$ the contribution of a single comparison is $O(n^6)$, while Harnack's inequality allows at most $O(n^2)$ families of ovals over each interval. These three factors account for the exponent twelve in Theorem~\ref{thm:main}.

\clearpage

\section{Preliminaries}\label{sec:basics}

\subsection{Common notation and the family of level curves}\label{prep:common}

We denote by $h$ the complex value of the Hamiltonian and reserve $t$ for a marked real height. The letter $\gamma$ will always denote a cycle on a level curve, $\Gamma$ an arc in the $h$-plane. In varying the Hamiltonian we keep the degree bounds and all the constants in \eqref{eq:params}--\eqref{eq:sharp} fixed. For convenience we collect here the notation used in the passage from real ovals to complex periods.

\begin{center}
\begingroup\small
\renewcommand{\arraystretch}{1.18}
\begin{tabular}{@{}p{34mm}p{107mm}@{}}
\toprule
Symbol & Meaning\\
\midrule
$\mathfrak z(t,\gamma), Z(H,\omega)$ & Contribution of the marked oval and the sum over all real ovals in \eqref{eq:count}.\\
$\mathcal N_{\mathcal R}(f)$ & Number of zeros of a nontrivial branch $f$ in $\mathcal R$, counted with complex multiplicities.\\
$\Sigma,\ U$ & Set of finite critical values and the punctured sphere $\PP^1\setminus(\Sigma\cup\{\infty\})$ for $H$ in general position.\\
$L_h,\ \overline{L}_h$ & Affine level curve and its projective closure.\\
$\V,\ f$ & Space of local periods for a fixed pair $(H,\omega)$ and an element of this space.\\
$\mathbf I,\ Y,\ F_j$ & Periods of the lifted cycles, the vector representing their derivatives of order $q$ and the exterior products in \eqref{met:jets}.\\
$\rho,\ G,\ G_j$ & Hyperbolic density on $U$, Hodge metric on compact homology and the metric it induces on the $j$th exterior power.\\
\bottomrule
\end{tabular}
\endgroup
\end{center}

\Needspace{6\baselineskip}\subsubsection{First variation and multiplicity}\label{real:var}

We begin by recalling how the multiplicity of a zero of an Abelian integral enters the count of limit cycles. Fix a regular oval at height $t$ and an analytic transversal through one of its points. As the kernel of $\dd H$ is tangent to the oval, we may use the energy $h$ as a coordinate on the transversal. In this coordinate the first return map associates to $h$ the energy $\mathcal P_\varepsilon(h)$ at the next intersection. The time of return is analytic in $(h,\varepsilon)$ near $(t,0)$. Indeed, at the unperturbed period the equation for the intersection of the trajectory with the transversal satisfies the hypotheses of the implicit function theorem.

The change in energy during one circuit is particularly easy to compute. Indeed, when we evaluate $\dd H$ and $\omega$ on the field $X_\varepsilon$ of \eqref{eq:sys}, the terms involving $PQ$ cancel and we obtain
\[
 \dd H(X_\varepsilon)=\varepsilon(H_xP+H_yQ)
                     =\varepsilon\omega(X_\varepsilon).
\]
Integration along the trajectory $\mathcal J_{\varepsilon,h}$ between successive intersections with the transversal now yields
\begin{equation}\label{eq:disp}
 \mathcal P_\varepsilon(h)-h
 =\varepsilon\int_{\mathcal J_{\varepsilon,h}}\omega
 =\varepsilon I_\gamma(h)+\varepsilon^2 \mathcal E_1(h,\varepsilon),
\end{equation}
with $\mathcal E_1$ analytic. To see this, rescale time by the return time. The integral then depends analytically on the parameters over a fixed interval of integration, and for $\varepsilon=0$ the path of integration is precisely the unperturbed oval.

Suppose that $I_\gamma$ has a zero of finite order $v$ at $t$. On a sufficiently small complex circle about $t$ enclosing no other zero we have $|\varepsilon \mathcal E_1|<|I_\gamma|$ for all sufficiently small $|\varepsilon|$. By Rouch\'e's theorem the displacement divided by $\varepsilon$ has exactly $v$ zeros inside the circle, counted with their complex multiplicities. For real $\varepsilon$ the return map is increasing and every periodic point of this map is therefore fixed. Consequently at most $v$ limit cycles can bifurcate from the oval. If $v=1$, the unique zero is real by conjugation and remains simple, so the corresponding limit cycle is hyperbolic. For an identically vanishing period the first variation alone yields no such conclusion.

Notice that regularity of the oval imposes no condition on the other components of its level curve. For instance, for $\upsilon=x^2+y^2$, $H=\upsilon(\upsilon-1)$ and $\omega=(\upsilon-1)(x\,\dd y-y\,\dd x)$, the level $h=0$ contains both the critical point at the origin and a regular circle. On the family of outer circles the integral equals $2\pi \upsilon(\upsilon-1)=2\pi h$. Omitting the critical values from the count would exclude a simple zero in this example.

\Needspace{4\baselineskip}\paragraph*{\textit{The case $n=1$.}}
The existence of a regular oval for $n=1$ implies that the quadratic part of $H$ is definite. Completing the squares and making affine changes of coordinates in the plane and on the energy axis, we can thus assume that $H=(x^2+y^2)/2$. These changes preserve both the degree bound on the form and the multiplicities of the zeros. By Green's formula the period is, up to orientation, the integral of $P_x+Q_y$ over the disk of radius $\sqrt{2h}$. A monomial odd in either variable integrates to zero, while the integral of $x^{2i}y^{2j}$ is proportional to $h^{i+j+1}$ by homogeneity. For $N\ge1$ the period therefore has the form $h\,\psi(h)$, $\deg\psi\le\lfloor(N-1)/2\rfloor$, and only the positive roots of $\psi$ enter the count. Conversely, for any such polynomial $\psi$ the form $\omega=\psi(H)(x\,\dd y-y\,\dd x)$ has the required degree bound and period $4\pi h\,\psi(h)$. Choosing $\psi$ of maximal degree with distinct positive roots proves the asserted equality. For $N=0$ every admissible form is exact.

\Needspace{7\baselineskip}\subsubsection{The punctured base and the marked fibers}\label{sec:metric}

From now on $n\ge2$. In Steps I and II we assume that $H$ is \emph{ultra-Morse}, i.e., its degree is $d$, the leading homogeneous part has $d$ distinct roots on $\PP^1$ and the critical points in the complex affine plane are nondegenerate and have pairwise distinct critical values. The approximation argument of Step III will dispense with all these assumptions.

Denoting the homogeneous components of $H$ by $H_\ell$, we write the equations of a level curve and its projective closure in the form
\[
 L_h=\{(x,y)\in\mathbb{C}^2:H(x,y)=h\},\qquad
 \overline{L}_h=\Big\{\sum_{\ell=0}^d X_0^{d-\ell}H_\ell(X_1,X_2)=hX_0^d\Big\}
 \subset\PP^2 .
\]
The equation on the line at infinity $X_0=0$ reduces to $H_d(X_1,X_2)=0$, independently of $h$. Thus all the finite fibers acquire the same $d$ marked points $E_\infty=\{\mathfrak p_1,\ldots,\mathfrak p_d\}$ on compactification. Each intersection with the line at infinity is transverse by simplicity of the corresponding root. A single real linear change of coordinates ensures that $X_1\ne0$ at all the marked points.

The same simplicity assumption excludes common zeros of the homogenizations of $H_x,H_y$ at infinity. Indeed, by Euler's identity any such zero on $\PP^1$ would be a multiple root of $H_d$. This also excludes a common component, as every projective plane curve meets the line at infinity. In the affine plane the nonvanishing of the Hessian at the critical points ensures that all intersections are simple. Hence by B\'ezout's theorem there are precisely $D=n^2$ critical points. Denoting by $\Sigma$ the set of their values and by $U$ the base of the family of regular fibers, we have
\[
 |\Sigma|=D,\qquad U=\PP^1\setminus(\Sigma\cup\{\infty\}).
\]
Each singular finite fiber has just one singularity, an ordinary double point. For $h\in U$ the projective curve $\overline{L}_h$ is smooth and necessarily connected, as any two components would intersect. By the genus formula for plane curves \cite[Chapter~2]{GH} the rank of its first homology group is $2g=(d-1)(d-2)=m$.

\Needspace{6\baselineskip}\subsubsection{Transport, periods and the kernel at infinity}\label{sec:transport}

The marking at infinity allows us to transport cycles on the affine and compact curves simultaneously. On a sufficiently small disk centered at $h_0\in U$ the pairs $(\overline{L}_h,E_\infty)$ are smoothly identified by diffeomorphisms
\[
 \mathfrak T_h\colon (\overline{L}_{h_0},E_\infty)\longrightarrow(\overline{L}_h,E_\infty),\qquad
 \mathfrak T_{h_0}=\mathrm{id},\qquad \mathfrak T_h(\mathfrak p_i)=\mathfrak p_i .
\]
We recall the construction, which will also be used near a singular fiber. In local holomorphic product coordinates $(z,h)$ we lift the two real coordinate fields on the base keeping $z$ constant. Near a marked section we choose the coordinate so that $z=0$ on the section. A partition of unity patches these local lifts into fields projecting onto the prescribed fields on the base and tangent to all the marked sections. Integrating the lifts along the segment from $h_0$ to $h$ defines $\mathfrak T_h$. Compactness of the inverse image of the segment ensures existence throughout the segment, and reversing the path produces the inverse map.

A family of homology classes $\gamma(h)$ on either curve is called \emph{flat} if $(\mathfrak T_h^{-1})_*\gamma(h)$ is constant. This definition is independent of the trivialization. Indeed, comparing two such trivializations along the segment from $h_0$ to $h$, we obtain an isotopy of the initial fiber starting at the identity and fixing all the marked points. The two induced maps on homology thus coincide. Covering a path in $U$ by such disks and subdividing it accordingly, we obtain transport along the path. Transport around the boundary of a small rectangle in any one disk is trivial. Subdividing a homotopy into such rectangles proves invariance under homotopy with fixed endpoints. The automorphism of the initial homology group associated with a loop is its monodromy.

The restriction of the fixed form $\omega$ to $L_h$ is closed, since locally it has the form $\psi(z)\,\dd z$ with $\psi$ holomorphic. By Stokes' formula its integral depends only on the affine homology class of the cycle. For a simply connected domain $\mathcal U\subset U$ with $h_0\in\mathcal U$ we define the space $\V$ of periods as the image of the linear map
\[
 \mathcal{H}_1(L_{h_0},\mathbb{C})\longrightarrow\mathcal O(\mathcal U),\qquad
 \gamma(h_0)\longmapsto \left(h\longmapsto\oint_{\gamma(h)}\omega\right).
\]
Here $\mathcal{H}_1(L_{h_0},\mathbb{C})$ is the first homology group, and $\gamma(h)$ is the flat continuation of $\gamma(h_0)$, so that its coefficients in any flat basis are constant. Analytic continuation along paths identifies the corresponding local spaces of periods.

To verify holomorphy, subdivide a representative of the cycle into arcs lying in product charts and continue their common endpoints along holomorphic sections in the overlaps. In each chart a primitive along the fibers, $\int_{z_*}^z \psi(\zeta,h)\,\dd\zeta$, is holomorphic in both variables. The sum of its increments along the arcs is therefore holomorphic in $h$. It coincides with the required period, since the deformed cycle varies continuously and hence represents the prescribed flat class. The same argument applies to an open path whose endpoints vary holomorphically.

\Needspace{4\baselineskip}\paragraph*{\textit{What disappears on filling the punctures.}}
A small positively oriented circle $\epsilon_i$ about $\mathfrak p_i$ bounds a disk on $\overline{L}_h$, although the integral of $\omega$ over this circle may well be nonzero. To describe the entire kernel of the map from affine to compact homology, choose disjoint open coordinate disks $B_i$ about the marked points and denote by $B_i^*=B_i\setminus\{\mathfrak p_i\}$ the corresponding punctured disks. The closed set $\overline{L}_h\setminus\bigcup_i B_i$ lies in the open set $L_h$. Excision in the pair $(\overline{L}_h,L_h)$ therefore yields
\[
 \mathcal{H}_k(\overline{L}_h,L_h;\Z)\simeq\bigoplus_i \mathcal{H}_k(B_i,B_i^*;\Z).
\]
Since $B_i$ is contractible and $B_i^*$ retracts onto $\epsilon_i$, the summand in degree one vanishes and the boundary map identifies that in degree two with $\Z[\epsilon_i]$. The fundamental class of the oriented surface $\overline{L}_h$ has local degree one at each marked point. Thus the relevant part of the exact sequence of the pair reads
\begin{equation}\label{met:ses}
 0\longrightarrow\Z\xrightarrow{\ \mathrm{diag}\ }\Z^d
 \xrightarrow{\ \partial\ }\mathcal{H}_1(L_h,\Z)
 \xrightarrow{\ \iota_*\ }\mathcal{H}_1(\overline{L}_h,\Z)\longrightarrow0 ,
\end{equation}
where $\mathrm{diag}(1)=(1,\ldots,1)$, $\partial(\mathbf e_i)=[\epsilon_i]$ and $\iota$ denotes the inclusion. The relation $\sum_i[\epsilon_i]=0$ is apparent from the boundary of the surface obtained by deleting the small disks. Exactness asserts that this is the only relation up to multiples. In particular, the rank of the affine homology group is $m+d-1=D$. Since transport preserves each marked point and its local orientation, the monodromy acts trivially on the kernel of $\iota_*$.

\Needspace{12\baselineskip}\subsection{Tools for Step I. Periods, metrics and angles}\label{prep:one}

Our estimates will use the nondegenerate intersection form on the compact curve. The Abelian integral, however, is initially defined on affine homology, and its values on the kernel of $\iota_*$ need not vanish. We first show how to pass to compact homology by differentiating the integral. We then introduce a metric on this homology and explain how bounds for logarithmic norms enter the estimates for the variation of argument.

\Needspace{7\baselineskip}\subsubsection{Differentiating away the periods at infinity}

By \eqref{met:ses} two flat affine lifts of a given compact class differ by a linear combination of the $[\epsilon_i]$ with constant coefficients. The number of differentiations needed to make the period independent of the lift can thus be estimated by computing residues at the marked points.

\Needspace{5\baselineskip}\begin{lemma}\label{met:res}
The period $I_{\epsilon_i}$ about each marked point is a polynomial in $h$ of degree at most $b_\infty=\lfloor(N+1)/d\rfloor$. In particular, the map $\gamma\mapsto I_\gamma^{(q)}$ factors through compact homology. For the space $\V^{(q)}=\{f^{(q)}:f\in\V\}$ we have
\[
 r=\dim_\mathbb{C}\V^{(q)}\le m,\qquad \dim_\mathbb{C}\V\le r+q .
\]
\end{lemma}
\begin{proof}
In the coordinates $u=1/x$, $v=y/x$ of the chart $X_1\ne0$, the equation near a marked point $(0,v_0)$ takes the form
\[
 \Phi(u,v)=\sum_{\ell=0}^d u^{d-\ell}H_\ell(1,v)=u^dh,\qquad
 \Phi_v(0,v_0)\ne0 .
\]
The implicit function theorem applied to $\Phi(u,v)=\zeta$ defines $v$ as a holomorphic function of $(u,\zeta)$ near $(u,\zeta)=(0,0)$. Substituting $\zeta=u^dh$ in its Taylor series, we obtain
\[
 v(u,h)=\sum_{\alpha,\beta\ge0}c_{\alpha\beta}u^{\alpha+d\beta}h^\beta .
\]
Thus every occurrence of $h^\beta$ is accompanied by a power of $u$ of order at least $d\beta$. This property is preserved both by multiplication and by the operator $u\partial_u$ with $h$ fixed. Since on the fiber
\[
 x^i y^k\,\dd x=-u^{-i-k-2}v^k\,\dd u,\qquad
 x^i y^k\,\dd y=u^{-i-k-2}v^k(uv_u-v)\,\dd u ,
\]
the residue depends only on the coefficient of $u^{i+k+1}$ in the holomorphic factor. As $i+k\le N$, this coefficient is a polynomial in $h$ of degree at most $b_\infty$. The integral over $\epsilon_i$ is $2\pi\ii$ times the residue and hence vanishes after $q=s+2>b_\infty$ differentiations. By \eqref{met:ses} the differentiated periods consequently span a space of dimension at most $m$. The kernel of differentiation of order $q$ on $\V$ consists of polynomials of degree less than $q$ and has dimension at most $q$.
\end{proof}

One differentiation may be insufficient even for $N=n$. Indeed, for $H=x^d+y^d$ and $\omega=x^{d-1}\dd y$ we have $v=v_0(1-hu^d)^{1/d}$, $v_0^d=-1$, whence the residue equals $-(d-1)v_0h/d$. Only transversality at infinity is needed for this calculation.

\Needspace{6\baselineskip}\paragraph*{\textit{Why keep all the minors?}}
The number of zeros of a linear combination can be arbitrarily large even if none of the basis functions has a zero. Already on the unit disk the two functions $1$ and $1+\pi_k(h)$ have no zeros for
\[
 \pi_k(h)=2^{-k}\prod_{i=1}^k(h-t_i),\qquad -1/2<t_1<\cdots<t_k<1/2 .
\]
Yet their difference has $k$ distinct real zeros. We need an estimate valid for \emph{every} linear combination with constant coefficients. To eliminate these coefficients we shall repeatedly divide and differentiate. Wronskians of all intermediate orders will occur in the numerators and denominators, and the choice of a suitable basis may depend on the arc on which we estimate them. It is therefore convenient to retain all the minors of each order until we have fixed the arc.

Choose a flat symplectic basis of compact homology and denote by $\mathbf I$ the column of periods over arbitrary flat affine lifts of its elements. We shall work with the vectors
\begin{equation}\label{met:jets}
 J=\begin{pmatrix}0&I_g\\-I_g&0\end{pmatrix},\qquad
 Y=J\mathbf I^{(q)},\qquad F_j=Y\wedge Y'\wedge\cdots\wedge Y^{(j-1)}
 \quad(1\le j\le r).
\end{equation}
The matrix $J$ of the intersection form identifies the differentiated period functional with a vector of compact homology. Indeed, on a flat class with coordinate column $v$ this functional takes the value $v^t\mathbf I^{(q)}=Y^tJv$. To check the transformation law, multiply the row of basis elements on the right by a constant real symplectic matrix $\mathsf B$. By independence of the lifts, the new column of differentiated periods is $\mathsf B^t\mathbf I^{(q)}$. The identity $J\mathsf B^t=\mathsf B^{-1}J$ shows that $Y$ transforms into $\mathsf B^{-1}Y$, exactly as $v$ transforms into $\mathsf B^{-1}v$. Since the transition matrices are constant, the derivatives of $Y$ with respect to $h$ obey the same law.

The coordinates of $F_j$ are precisely the Wronskians of $j$ components of $Y$. At least one of them is nonzero as a function. Indeed, the components span $\V^{(q)}$, so we may choose $j$ linearly independent ones. By Gaussian elimination with constant coefficients on their Taylor series at an ordinary point, we reduce them to series of distinct orders $\nu_1<\cdots<\nu_j$. In the Wronskian of these series the initial coefficient is the product of the leading coefficients multiplied by $\prod_{i<k}(\nu_k-\nu_i)$. This is the Vandermonde determinant, since the falling factorials are monic polynomials of consecutive degrees. Thus the zeros of $F_j$ are isolated. If $r=0$, all the periods are polynomials of degree less than $q$ and no exterior products occur.

\Needspace{7\baselineskip}\subsubsection{The singular part of the period column}\label{sec:singular}

Having dealt with the punctures of the fibers, we turn to the punctures of the parameter sphere. Near each of them we fix a branch on a sector of bounded argument and measure vectors in the Euclidean norm of a flat basis. For the subsequent count of zeros we need uniform control only of the exponents in the estimates. The implied constants may depend on $H$, $\omega$ and the sector.

\Needspace{4\baselineskip}\paragraph*{\textit{A finite critical value.}}
Fix $\xi\in\Sigma$ and write $\tau=h-\xi$. In suitable holomorphic Morse coordinates at the node we have $H-\xi=z\zeta$. For $0<|\tau|<\epsilon_{0}^2$ a small closed bidisk of radius $\epsilon_{0}$ cuts out of the fiber the annulus
\[
 \zeta=\tau/z,\qquad |\tau|/\epsilon_{0}\le |z|\le\epsilon_{0} .
\]
Two paths in this annulus suffice for the calculation. One is its positively oriented core $\kappa_\xi(\tau)$, $|z|=\sqrt{|\tau|}$, the other a crossing $\mathfrak c_\xi(\tau)$ from $(\epsilon_{0},\tau/\epsilon_{0})$ to $(\tau/\epsilon_{0},\epsilon_{0})$. We choose the latter to be the projection of the segment joining $\log\epsilon_{0}$ to $\log \tau-\log\epsilon_{0}$ in the $\log z$ plane. As $\tau$ makes one positive circuit about zero, the crossing acquires one extra turn around the core. It is this crossing that accounts for the logarithmic term common to the periods.

To justify the reduction to these two paths, delete the interior of the bidisk and small open disks about the marked points at infinity. The remaining compact surfaces with boundary form a smooth bundle over a neighborhood of $\tau=0$, including the central value. Indeed, the projection is a submersion both in the interior and on the boundary. In the construction of Section~\ref{sec:transport} we may therefore take the lifted fields tangent to the boundary and following the two prescribed endpoints of the crossing.

Choose a representative transverse to the boundary circles of the annulus. On each circle move the points of intersection to the chosen endpoint by inserting the same boundary arc with opposite orientations in the two adjoining paths. The integrals over the exterior pieces extend holomorphically across $\tau=0$ by the argument with local primitives. Each interior piece is a loop, possibly after subtraction of a crossing with the appropriate sign. The winding number of this loop is constant on the sector, so its integral is a fixed multiple of the period over the core.

In a slightly larger bidisk expand $\omega=\sum_{i,k\ge0}z^i\zeta^k(A_{ik}\,\dd z+B_{ik}\,\dd\zeta)$. After substitution of $\zeta=\tau/z$ only two families of terms contain the power $z^{-1}$. Together they contribute $\varphi(\tau)\,\dd z/z$, where
\[
 \varphi(\tau)=\sum_{k\ge0}(A_{k,k+1}-B_{k+1,k})\tau^{k+1}.
\]
The period over the core is thus $\int_{\kappa_\xi(\tau)}\omega=2\pi\ii \varphi(\tau)$, while the same terms contribute $\varphi(\tau)(\log \tau-2\log\epsilon_{0})$ to the integral over the crossing. Integration of the remaining monomials over $\mathfrak c_\xi(\tau)$ yields, omitting the respective coefficients,
\[
 \frac{\tau^{i+1}\epsilon_{0}^{k-i-1}-\tau^k\epsilon_{0}^{i-k+1}}{i-k+1},\qquad
 -\frac{\tau^i\epsilon_{0}^{k+1-i}-\tau^{k+1}\epsilon_{0}^{i-k-1}}{i-k-1}
\]
for each nonzero denominator. Both polynomials are bounded in modulus by $2\epsilon_{0}^{i+k+1}$ on $|\tau|\le\epsilon_{0}^2$. Restoring the coefficients, we obtain a normally convergent series. Thus the entire column of periods has the form
\begin{equation}\label{met:node}
 \mathbf I=\mathbf R(\tau)+\mathbf b\,\varphi(\tau)\log \tau,\qquad \varphi(0)=0,
\end{equation}
where $\mathbf R,\varphi$ are holomorphic at the origin and the entries of the constant column $\mathbf b$ are the signed numbers of crossings.

For the exterior products the important feature of this expansion is that the singular parts of all the columns $Y,Y',\ldots$ lie in the same direction $J\mathbf b$. Indeed, with $\varphi_k=(\varphi\log \tau)^{(q+k)}$ we have
\[
 Y^{(k)}=J\mathbf R^{(q+k)}+\varphi_kJ\mathbf b,\qquad
 \varphi_k=O\bigl(|\tau|^{1-q-k}(1+|\log|\tau||)\bigr)
\]
by the product rule, since $\varphi(0)=0$. Every summand in the expansion of $F_j$ involving two singular parts vanishes by alternation. It suffices therefore to retain the largest singularity of a single column, corresponding to $k=j-1$. We conclude that
\begin{equation}\label{met:finite}
 |F_j|=O\bigl(|\tau|^{-j-s}(1+|\log|\tau||)\bigr).
\end{equation}

\Needspace{4\baselineskip}\paragraph*{\textit{Large levels.}}
Near infinity we rescale the level curves by setting $\upsilon=h^{-1/d}$, $(x,y)=(\xi_1,\xi_2)/\upsilon$. In the new coordinates their equation becomes
\[
 \sum_{\ell=0}^d\upsilon^{d-\ell}H_\ell(\xi_1,\xi_2)=1 .
\]
By Euler's identity the limiting affine curve $H_d=1$ is smooth. Its projective closure meets the line at infinity transversally, so by compactness the marked projective family is smooth over a full disk about $\upsilon=0$. In this family a flat cycle on the sector extends by transport through the origin, with representatives disjoint from the marked sections. On each fiber we have
$\upsilon^{N+1}x^iy^k\,\dd x=\upsilon^{N-i-k}\xi_1^i\xi_2^k\,\dd \xi_1$, and similarly for $\dd y$. The rescaled form is thus holomorphic along these representatives even for $\upsilon=0$. Applying the argument with local primitives to its periods, we obtain
\begin{equation}\label{met:infty}
 f(h)=\upsilon^{-(N+1)}\psi_\infty(\upsilon),\qquad \psi_\infty\ \text{holomorphic at }0 .
\end{equation}
Since $\dd/\dd h=-(\upsilon^{d+1}/d)\,\dd/\dd\upsilon$, differentiation with respect to $h$ increases the lower bound for the order in $\upsilon$ by $d$. Writing $\lambda=q-(N+1)/d>0$ and adding the orders of the successive factors of $F_j$, we arrive at the estimates
\begin{equation}\label{met:decay}
 |Y^{(k)}|=O(|h|^{-\lambda-k}),\qquad
 |F_j|=O(|h|^{-j\lambda-j(j-1)/2}).
\end{equation}
These estimates hold in any flat basis. To use them globally we need a norm of $F_j$ independent of this choice.

\Needspace{7\baselineskip}\subsubsection{Measuring a cycle by its periods}\label{read:bilinear}

We intend to integrate a differential inequality for $\log\norm{F_j}$ over the parameter sphere. If we cut the sphere to make the periods single-valued, the values of this logarithm on the two banks of each cut must agree. The Euclidean norm in flat coordinates need not have this property. Even on a torus, replacing the basis $(\alpha,\beta)$ by $(\alpha,\beta+\alpha)$ changes the coordinates of the same cycle $\beta$ from $(0,1)$ to $(-1,1)$. We shall instead measure a real cycle by the supremum of the absolute values of its periods over all holomorphic differentials of unit norm. These auxiliary differentials are holomorphic on the compact curve, whereas the original form $\omega$ may have poles at infinity.

\Needspace{4\baselineskip}\paragraph*{\textit{The bilinear relations.}}
Fix a fiber $\mathcal C=\overline{L}_h$ and a canonical system of oriented loops $\alpha_k,\beta_k$ on it, with $\alpha_i\cdot\beta_k=\delta_{ik}$. We denote by $a_k(\theta),b_k(\theta)$ the integrals of a smooth closed one-form $\theta$ over these loops. For any two such forms with real or complex coefficients, the Riemann bilinear identity \cite[Section~III.3]{FK} (see also \cite[Chapter~2]{GH}) reads
\[
 \int_{\mathcal C}\theta\wedge\psi
   =\sum_{k=1}^g\bigl(a_k(\theta)b_k(\psi)-b_k(\theta)a_k(\psi)\bigr).
\]
To fix the signs, cut $\mathcal C$ along the chosen loops. On the resulting polygon $\theta$ has a primitive $\Psi$, and by Stokes' formula the integral on the left reduces to the integral of $\Psi\psi$ along the boundary. On the four successive sides $\alpha_k,\beta_k,\alpha_k^{-1},\beta_k^{-1}$ the increments of $\Psi$ are respectively
\[
 a_k(\theta),\quad b_k(\theta),\quad -a_k(\theta),\quad -b_k(\theta).
\]
At corresponding points on the two copies of $\alpha_k$, one obtains the value of $\Psi$ on the reversed copy by adding $b_k(\theta)$ to its value on the first. Taking the opposite orientations into account, we obtain $-b_k(\theta)a_k(\psi)$ from these two sides and, similarly, $a_k(\theta)b_k(\psi)$ from the two copies of $\beta_k$. Summing over the handles proves the identity. Its right hand side is the symplectic pairing of the period columns and hence is unchanged under any real symplectic change of basis.

For a holomorphic differential $\varphi=\kappa(z)\,\dd z$ in a local coordinate $z=u+\ii v$ one has
\[
 \frac{\ii}{2}\varphi\wedge\bar\varphi=|\kappa(z)|^2\,\dd u\wedge\dd v .
\]
By the bilinear identity for $\varphi,\bar\varphi$, vanishing of all the $\alpha$-periods therefore implies that $\varphi$ vanishes identically. To prove that these periods can be assigned arbitrarily, it suffices to exhibit $g$ independent holomorphic differentials. For our curves we can take
\[
 x^i y^k\frac{\dd x}{H_y}=-x^i y^k\frac{\dd y}{H_x},
 \qquad i,k\ge0,\quad i+k\le d-3 .
\]
At each point of the smooth affine curve $L_h$ at least one of the two expressions is regular. In the chart $u=1/x$, $v=y/x$, $\Phi=u^dH(1/u,v/u)$ of Lemma~\ref{met:res} the first expression becomes $-u^{d-3-i-k}v^k\,\dd u/\Phi_v$, holomorphic also at infinity. Any nontrivial linear relation among the differentials would force a nonzero polynomial of degree less than $d$ to vanish on an irreducible curve of degree $d$. Thus the differentials are independent and their $\alpha$-period matrix is invertible.

On the universal cover of $U$ the chosen basis of cycles extends by transport to a single-valued basis. All the periods are holomorphic there by the argument with local primitives in Section~\ref{prep:common}. Multiplying the column of differentials on the left by the inverse of the $\alpha$-period matrix, we obtain a normalized basis $\varphi_i$ with period matrix $(I_g,\Omega)$, $\Omega_{ik}=\int_{\beta_k}\varphi_i$. Applying the bilinear identity successively to the pairs $\varphi_i,\varphi_k$ and $\varphi_i,\bar\varphi_k$ and observing that $\varphi_i\wedge\varphi_k=0$, we conclude that
\[
 \Omega=X+\ii T,\qquad \Omega^t=\Omega,\qquad
 \frac{\ii}{2}\int_{\mathcal C}\varphi_i\wedge\bar\varphi_k=T_{ik}.
\]
In particular, the squared norm of a differential $\varphi[\mathbf l]=\sum_i l_i\varphi_i$ is
\[
 \frac{\ii}{2}\int_{\mathcal C}\varphi[\mathbf l]\wedge
 \overline{\varphi[\mathbf l]}=\mathbf l^*T\mathbf l>0
 \qquad (0\ne\mathbf l\in\mathbb{C}^g).
\]
We shall use the positivity of $T$ twice, in defining the norm of a cycle and in estimating its variation by Schwarz's lemma.

\Needspace{4\baselineskip}\paragraph*{\textit{The Hodge norm and its dual.}}\label{read:hodge}
A closed real one-form with zero periods has a single-valued primitive. Thus prescribing its periods amounts to fixing its class modulo exact forms. We recall why the representative of least norm in this class is harmonic. In the conformal coordinates introduced above, the rotation $\star\dd u=\dd v$, $\star\dd v=-\dd u$ is independent of the choice of chart. The equations $\dd\lambda=\dd(\star\lambda)=0$ defining a harmonic real one-form $\lambda$ are precisely the Cauchy--Riemann equations for the holomorphy of $\lambda+\ii\star\lambda$.

It follows that we may seek the harmonic representative with prescribed real period columns $\mathbf t_\alpha,\mathbf t_\beta$ in the form $\lambda=\Re\varphi[\mathbf l]$. In terms of the real and imaginary parts $\mathbf l=\mathbf l_1+\ii\mathbf l_2$ the period equations read
\[
 \mathbf l_1=\mathbf t_\alpha,\qquad X\mathbf l_1-T\mathbf l_2=\mathbf t_\beta ,
\]
which determine both columns uniquely by invertibility of $T$. The squared Hodge norm of the class is
\[
 \int_{\mathcal C}\lambda\wedge\star\lambda
 =\frac{\ii}{2}\int_{\mathcal C}\varphi[\mathbf l]\wedge
 \overline{\varphi[\mathbf l]}=\mathbf l^*T\mathbf l .
\]
To verify minimality, observe that $\lambda$ is orthogonal to every exact form $\dd\kappa$. Indeed,
$\int_{\mathcal C}\dd\kappa\wedge\star\lambda
=\int_{\mathcal C}\dd(\kappa\star\lambda)=0$ by Stokes' formula, so the increase in squared norm is precisely the squared norm of the added form.

The integral of $\lambda$ over a real cycle $\gamma$ with coordinate columns $\mathbf a,\mathbf b$ equals $\Re(\mathbf l^t\mathbf z)$, where $\mathbf z=\mathbf a+\Omega\mathbf b$. By duality the squared norm of this cycle is
\[
 \begin{aligned}
 \norm{\gamma}^2
 &=\sup_{\mathbf l\ne0}\frac{|\Re(\mathbf l^t\mathbf z)|^2}{\mathbf l^*T\mathbf l}
   =\sup_{\mathbf l\ne0}\frac{|\mathbf l^t\mathbf z|^2}{\mathbf l^*T\mathbf l}\\
 &=\mathbf z^*T^{-1}\mathbf z
   =(\mathbf a+X\mathbf b)^tT^{-1}(\mathbf a+X\mathbf b)+\mathbf b^tT\mathbf b .
 \end{aligned}
\]
Indeed, multiplication of $\mathbf l$ by a suitable complex number of modulus one makes $\mathbf l^t\mathbf z$ real and leaves the denominator unchanged. The second supremum is evaluated by the Cauchy--Schwarz inequality, attained for $\mathbf l=T^{-1}\bar{\mathbf z}$ if $\mathbf z\ne0$.

It is essential here to take the dual norm first on real homology. For complex coefficients the column $\mathbf a+\Omega\mathbf b$ may vanish on a nonzero cycle. Extending the last real quadratic form to a Hermitian metric on complex homology, we obtain the matrix
\begin{equation}\label{met:G}
 G=\begin{pmatrix}
 T^{-1}&T^{-1}X\\ XT^{-1}&T+XT^{-1}X
 \end{pmatrix},\qquad \det G=1,\qquad G^{-1}=J^tGJ .
\end{equation}
To verify the two identities, factor $G$ as the product of a lower block triangular matrix with identity diagonal and lower block $X$, the matrix $\operatorname{diag}(T^{-1},T)$ and the transpose of the first factor. All three factors are symplectic. In particular, under the identification in \eqref{met:jets} the differentiated period functional and its representing vector have the same norm,
\[
 (\mathbf I^{(q)})^*G^{-1}\mathbf I^{(q)}
 =(J\mathbf I^{(q)})^*G(J\mathbf I^{(q)})=\norm{Y}_G^2 .
\]
Under a symplectic change of flat basis by $\mathsf B$ the metric matrix becomes $\mathsf B^tG\mathsf B$, while $Y$ and each of its derivatives transform by $\mathsf B^{-1}$. The induced norms of all the exterior products $F_j$ are therefore single-valued on $U$, as required.

\Needspace{7\baselineskip}\subsubsection{Hyperbolic length and variation of the Hodge norm}\label{read:hyperbolic}

How rapidly can the norm of a flat class vary with the fiber? In genus one our formula for $\mathbb{C}/(\Z+\tau\Z)$ measures the length of a cycle in the flat metric rescaled to area one. As $\tau$ varies along the imaginary axis, $\tau=\ii \upsilon$, the two basis cycles have lengths $\upsilon^{-1/2}$ and $\upsilon^{1/2}$. One length increases as the other decreases, yet the absolute values of their logarithmic differentials coincide and are equal to
\[
 \frac{|\dd \upsilon|}{2\upsilon}=\frac12\,\frac{|\dd\tau|}{\Im\tau}.
\]
The last quotient is the hyperbolic length element of the upper half-plane. For a family of marked tori the modulus $\tau$ is a holomorphic function on the universal cover of the base. By Schwarz--Pick the hyperbolic length of the image of a path under $\tau$ cannot exceed that of the path itself. We shall see that the factor $1/2$ in the estimate for a flat class persists in arbitrary genus.

\Needspace{4\baselineskip}\paragraph*{\textit{The scale on the parameter sphere.}}
To compare Hodge norms on different fibers $\overline{L}_h$ we measure lengths on $U$ in the complete hyperbolic metric $\rho(h)|\dd h|$ of curvature $-1$. The domain $U$ is a sphere with $D+1$ punctures, infinity included, so its universal cover is the unit disk $\mathbb D$ by the uniformization theorem \cite[Chapter~IV]{FK}. For the metric properties of coverings we refer to \cite[Theorems~10.2--10.4]{BM}. The length of a path is the length of any of its lifts in the metric $2|\dd z|/(1-|z|^2)$, invariant under all automorphisms of the disk. For a covering map $\pi_0$ with $\pi_0(0)=h_0$ we have the normalization and area identities
\begin{equation}\label{met:area}
 \rho(h_0)|\pi_0'(0)|=2,\qquad
 \int_U\rho^2\,\dd A=2\pi(D-1),\qquad
 \dd A=\dd {h_1}\,\dd {h_2}\quad(h={h_1}+\ii {h_2}).
\end{equation}

The first identity admits a useful extremal interpretation. Every holomorphic map $\phi\colon\mathbb D\to U$ with $\phi(0)=h_0$ lifts through $\pi_0$ to a self-map of the disk fixing zero. Applying Schwarz's lemma to the lift and taking $\phi=\pi_0$ for equality, we obtain
\[
 \frac{2}{\rho(h_0)}=\max_{\phi(0)=h_0}|\phi'(0)|.
\]
In this maximum the disk is allowed to wind around a puncture. The same lifting argument on the universal covers proves that a holomorphic map between hyperbolic surfaces cannot increase hyperbolic length. Applied to the inclusion of a subdomain $\mathcal U\subset U$, this implies $\rho_U\le\rho_{\mathcal U}$ on $\mathcal U$.

The importance of allowing such winding is apparent already for a punctured disk. Under the covering $z=R\exp(\ii\zeta)$ of $0<|z|<R$ by the upper half-plane \cite[Section~12.1]{BM}, the length element $|\dd\zeta|/\Im\zeta$ descends to
\[
 \frac{|\dd z|}{|z|\log(R/|z|)} .
\]
Comparison with the Euclidean disk of radius $|z|$ centered at $z$ would bound the density near zero by $2/|z|$, whose square has divergent integral. The logarithm in the denominator makes the hyperbolic area near the puncture finite.

More precisely, each end of $U$ is a cusp, isometric to the quotient of a half-plane above a horizontal line by $\zeta\mapsto\zeta+1$. The part above height $\ell$ has area $1/\ell$, and its bounding horocycle has length $1/\ell$ and absolute geodesic curvature one. Hence the boundary terms in the Gauss--Bonnet formula tend to zero as the horocycles recede into the cusps. Since $\chi(U)=1-D$, we obtain the second identity in \eqref{met:area}. In particular, the integral of $\rho^2$ remains constant even as two punctures approach one another.

\Needspace{4\baselineskip}\paragraph*{\textit{A direct area estimate.}}
We shall need only an upper bound for the area. There is a direct proof of this bound by circular means which also explains the argument we shall use for logarithmic norms. In terms of a local inverse $\zeta$ of the covering we have $\rho=2|\zeta'|/(1-|\zeta|^2)$. As $\log|\zeta'|$ is harmonic, direct differentiation shows that $\Delta\log\rho=\rho^2$, where $\Delta=\partial_{h_1}^2+\partial_{h_2}^2$. At a finite puncture $\xi$ consider the mean
\[
 M_\xi(\ell)=\frac1{2\pi}\int_0^{2\pi}\log\rho(\xi+e^{\ell+\ii\theta})\,\dd\theta .
\]
In logarithmic polar coordinates the angular second derivative has mean zero. Consequently $M_\xi''(\ell)$ equals the mean of $e^{2\ell}\rho^2$ on the circle, so that $M_\xi$ is convex. Comparison with the punctured disk of radius $R$ centered at $\xi$ and containing no other puncture yields
\[
 M_\xi(\ell)\le-\ell-\log(\log R-\ell)\qquad(\ell<\log R).
\]
A tangent of slope less than $-1$ would eventually lie above this bound as $\ell\to-\infty$, contrary to convexity. At infinity the mean $M_{\rm out}(\ell)$ on $|h|=e^\ell$ is likewise convex for $\ell>\log R_0$ with $R_0$ sufficiently large. Comparison in the coordinate $1/h$ yields
$M_{\rm out}(\ell)\le-\ell-\log(\ell-\log R_0)$. Considering the tangents as $\ell\to+\infty$, we now conclude that $M_{\rm out}'(\ell)\le-1$.

In the large disk of radius $e^{\ell_*}$ centered at the origin delete disjoint small disks of radii $e^{\ell_\xi}$ centered at the finite punctures. By Green's formula on the resulting domain $\mathcal U_*$,
\[
 \frac1{2\pi}\int_{\mathcal U_*}\rho^2\,\dd A
 =M_{\rm out}'(\ell_*)-\sum_{\xi\in\Sigma}M_\xi'(\ell_\xi)\le D-1 .
\]
An exhaustion of $U$ by such domains proves the required bound. The radii used in the comparisons may depend on the configuration of the punctures, but the bounds for the slopes are independent of these radii.

\Needspace{4\baselineskip}\paragraph*{\textit{Three estimates for the moving norm.}}
To compare norms of a flat class at the endpoints of a path we need a bound for the first derivative of the metric. In estimating the Laplacian of a logarithmic norm we shall also encounter a mixed second derivative. In flat coordinates, with $h=h_1+\ii h_2$, $\partial_h=(\partial_{h_1}-\ii\partial_{h_2})/2$ and $\partial_{\bar h}=(\partial_{h_1}+\ii\partial_{h_2})/2$, we use the notation
\[
 \Theta=G^{-1}\partial_hG,\qquad G_j=\bigwedge\nolimits^j G,\qquad
 \Theta_j=G_j^{-1}\partial_hG_j,\qquad m_j=\min(j,m-j).
\]
The scalar product of two decomposable vectors in the metric $G_j$ is the determinant of the matrix of scalar products of their respective factors. For a holomorphic column $F$ in the $j$th exterior power we have
\[
 \partial_h(F^*G_jF)=F^*G_j(F'+\Theta_j F).
\]
Thus the term involving $\Theta_j$ accounts for the variation of the metric. Differentiating once more with respect to $\bar h$ to form the Laplacian introduces $\partial_{\bar h}\Theta_j$. We give the calculation in detail to specify the constants in the estimates. For the underlying curvature formulas see Griffiths \cite[(4.13) and (5.2)]{Griff} and Schmid \cite[Lemmas~(7.14) and (7.18)]{Schmid}. A related variational formula along the Teichm\"uller flow appears in Forni \cite[formula~(2.14)]{Forni}.

\Needspace{5\baselineskip}\begin{lemma}\label{lem:metric}
For every $1\le j\le m$ and every nonzero flat vector $v$ in the $j$th exterior power we have
\begin{equation}\label{met:metric}
 \begin{aligned}
 \norm{\Theta_j}_{G_j}&\le m_j\rho,\qquad
 \norm{\partial_{\bar h}\Theta_j}_{G_j}\le\tfrac12m_j\rho^2,\\
 \bigl|\dd\log\norm{v}_{G_j}\bigr|&\le\tfrac12m_j\rho\,|\dd h|.
 \end{aligned}
\end{equation}
The first two inequalities are for the operator norms in the indicated fiber metrics, the last for the differential along an arbitrary piecewise smooth path.
\end{lemma}
\begin{proof}
\emph{The derivative of the period matrix.}
We may choose a convenient flat basis at the point $h_0$ where the estimates are to be proved. Indeed, a constant symplectic change of basis $\mathsf B$ conjugates $\Theta$ to $\mathsf B^{-1}\Theta \mathsf B$ and preserves its operator norm in the corresponding metric. Write $X_{\rm nor}=X(h_0)$, $T_{\rm nor}=T(h_0)$ and consider the symplectic matrix
\[
 \mathsf B_{\rm nor}=\begin{pmatrix}
 T_{\rm nor}^{1/2}&-X_{\rm nor}T_{\rm nor}^{-1/2}\\0&T_{\rm nor}^{-1/2}
 \end{pmatrix},
\]
where the square roots are positive definite. After multiplying $(I_g,\Omega)$ on the right by $\mathsf B_{\rm nor}$ we restore the normalization of the differentials by multiplication on the left by $T_{\rm nor}^{-1/2}$. This replaces $\Omega$ by $T_{\rm nor}^{-1/2}(\Omega-X_{\rm nor})T_{\rm nor}^{-1/2}$. Thus we may assume $\Omega(h_0)=\ii I_g$ and $G(h_0)=I_m$. We keep this basis fixed throughout a neighborhood of $h_0$, so the change of basis contributes no derivatives.

On the universal covering disk the marked period matrix $\widehat\Omega$ now takes the value $\ii I_g$ at the origin. To apply Schwarz's lemma we use the matrix analogue of the map of the upper half-plane onto the disk, the Cayley transform
\[
 \mathsf C=(\widehat\Omega-\ii I_g)\mathsf C_+^{-1},\qquad
 \mathsf C_+=\widehat\Omega+\ii I_g .
\]
Since $\Im\widehat\Omega$ is positive definite, $\mathsf C_+$ is invertible. Direct multiplication shows that
$\mathsf C_+^*(I_g-\mathsf C^*\mathsf C)\mathsf C_+=4\Im\widehat\Omega>0$.
Thus for any two unit columns $u,v$ the holomorphic function $u^*\mathsf C v$ maps the disk into itself and vanishes at the origin. Taking the supremum over $u,v$ in Schwarz's lemma, we obtain $\norm{\mathsf C'(0)}\le1$. Differentiating the Cayley transform at zero, where its numerator vanishes, and using \eqref{met:area}, we conclude that
\[
 B=\Omega'(h_0),\qquad
 \mathsf C'(0)=\frac{\pi_0'(0)}{2\ii}B,\qquad
 \norm B\le\rho(h_0).
\]

\emph{The mixed derivative.}
The entries of $X$ and $T$ are harmonic, so $X_{h\bar h}=T_{h\bar h}=0$. The computation therefore involves only $B$ and $B^*$, which need not commute. Writing $K=T^{-1}$, we have $K_h=-KT_hK$. At the normalized point $h_0$ it follows from the holomorphy and symmetry of $\Omega$ that
\[
 \begin{gathered}
 X_h=B/2,\qquad X_{\bar h}=B^*/2,\qquad
 T_h=B/(2\ii),\qquad T_{\bar h}=-B^*/(2\ii),\\
 \Theta=G_h=\tfrac12\begin{pmatrix}\ii B&B\\ B&-\ii B\end{pmatrix},
 \qquad G_{\bar h}=\Theta^* .
 \end{gathered}
\]
For the mixed derivative we must differentiate the four blocks in \eqref{met:G} before substituting $X=0$, $K=I_g$. In this order we obtain
\[
 \begin{aligned}
 K_{h\bar h}&=T_{\bar h}T_h+T_hT_{\bar h}=(B^*B+BB^*)/4,\\
 (KX)_{h\bar h}&=-T_hX_{\bar h}-T_{\bar h}X_h
      =\ii(BB^*-B^*B)/4,\\
 (XK)_{h\bar h}&=-\ii(BB^*-B^*B)/4,\\
 (T+XKX)_{h\bar h}&=X_hX_{\bar h}+X_{\bar h}X_h=(BB^*+B^*B)/4 .
 \end{aligned}
\]
In the last line every term vanishes unless the two derivatives act on different copies of $X$. Comparing the resulting blocks with those of the two products $\Theta\Theta^*$ and $\Theta^*\Theta$, we obtain
\[
 G_{h\bar h}=\tfrac12(\Theta\Theta^*+\Theta^*\Theta),\qquad
 \partial_{\bar h}\Theta=G_{h\bar h}-\Theta^*\Theta
 =\tfrac12(\Theta\Theta^*-\Theta^*\Theta).
\]

The matrix factor $\tfrac12\bigl(\begin{smallmatrix}\ii&1\\1&-\ii\end{smallmatrix}\bigr)$ in the tensor product expression for $\Theta$ has norm one and square zero. Consequently $\norm{\Theta}=\norm B$ and $\Theta^2=0$. In particular the positive operators $\Theta\Theta^*$ and $\Theta^*\Theta$ have mutually orthogonal images. Both their sum and their difference therefore have norm $\norm{\Theta}^2$, whence $\norm{\partial_{\bar h}\Theta}\le\rho^2/2$. The same observation applies to the self-adjoint derivative $\dot G$ along a path through $h_0$. At this point we have
\[
 \dot G=\Theta\dot h+\Theta^*\overline{\dot h},\qquad
 (\dot G)^2=|\dot h|^2(\Theta\Theta^*+\Theta^*\Theta),\qquad
 \norm{\dot G}\le\rho|\dot h|.
\]
Estimating the two terms of $\dot G$ separately by the triangle inequality would lose a factor of two.

\emph{Exterior powers.}
Differentiating a product of $j$ factors introduces a factor $j$ in the estimate. For $j>m/2$ we can improve this bound by using the constancy of the volume form in \eqref{met:G} and passing to the complementary power of order $m-j$. Denote by $\mathfrak d_j(B_0)$ the coefficient of $\epsilon$ in $\bigwedge^j(I_m+\epsilon B_0)$. On a decomposable vector this operator acts by summing the results of applying $B_0$ to one factor at a time. As $G_h=G\Theta$, differentiation of $G_j$ yields
\[
 \Theta_j=\mathfrak d_j(\Theta),\qquad
 \partial_{\bar h}\Theta_j=\mathfrak d_j(\partial_{\bar h}\Theta).
\]
Restricting the corresponding operator on the tensor product to alternating tensors, we obtain $\norm{\mathfrak d_j(B_0)}\le j\norm{B_0}$. On the other hand, exterior multiplication on a fiber $\mathcal E$ identifies $\bigwedge^j\mathcal E$ isometrically with $(\bigwedge^{m-j}\mathcal E)^*\otimes\det\mathcal E$, as is evident in an orthonormal basis. Differentiating this pairing, we find
\[
 \mathfrak d_j(B_0)v\wedge u+v\wedge\mathfrak d_{m-j}(B_0)u
 =(\operatorname{tr}B_0)\,v\wedge u .
\]
If $B_0$ has trace zero, the two operators on complementary powers are therefore negative transposes of one another. Their norms coincide, so the bound improves to $m_j\norm{B_0}$. Now $\operatorname{tr}\Theta=\partial_h\log\det G=0$ identically. Hence $\partial_{\bar h}\Theta$ is traceless as well, and so is $\dot G$ at the normalized point. Applying the improved bound to $\Theta$ and $\partial_{\bar h}\Theta$ proves the first two inequalities in \eqref{met:metric}. Finally, at $h_0$ we have $\dot G_j=\mathfrak d_j(\dot G)$, and the coordinates of a flat vector $v$ are constant along the path. Thus
\[
 \left|\frac{\dd}{\dd\tau}\log\norm v_{G_j}\right|
 =\frac{|v^*\dot G_jv|}{2v^*G_jv}
 \le\tfrac12m_j\norm{\dot G}\le\tfrac12m_j\rho|\dot h|.
\]
Here $\tau$ denotes the path parameter. Since $h_0$ was arbitrary, the last estimate holds on each smooth piece of the path.
\end{proof}

Integrating the last inequality along a path of hyperbolic length $\ell$, we obtain for a transported vector
\[
 e^{-m_j\ell/2}\le
 \frac{\norm{v_{\rm end}}_{G_j}}{\norm{v_{\rm start}}_{G_j}}
 \le e^{m_j\ell/2}.
\]
For a closed path we are comparing two vectors in the same fiber. In Step~II this will allow us to estimate the monodromy around the middle circle of a wide annulus. For Step~I we need the integral of the mixed derivative estimate. In view of \eqref{met:area} we have
\[
 \int_U\norm{\partial_{\bar h}\Theta_j}_{G_j}\,\dd A
 \le \pi m_j(D-1),
\]
uniformly in the positions of the punctures. In passing from this estimate to one for the Laplacian of the logarithmic norm we must take account of the singularities both at the common zeros of the components and at the punctures.

\Needspace{7\baselineskip}\subsubsection{Logarithmic singularities and signed measures}\label{sec:potential}

We recall how the Cauchy--Riemann equations relate the variation of argument to the logarithm of the modulus. In the coordinate $h={h_1}+\ii {h_2}$ associate with a smooth real function $u$ the one-form
\[
 \alpha_u=\operatorname{Im}(2\partial_hu\,\dd h)
          =-u_{h_2}\,\dd {h_1}+u_{h_1}\,\dd {h_2},\qquad
 \dd\alpha_u=(\Delta u)\,\dd A,\qquad
 \Delta=4\partial_{\bar h}\partial_h .
\]
If $\varphi$ is holomorphic and nonvanishing, the Cauchy--Riemann equations for a local logarithm read $\alpha_{\log|\varphi|}=\dd\arg\varphi$. On a positively oriented circle the restriction of $\alpha_u$ is the outward normal derivative of $u$ multiplied by the element of arc length. Denoting by $M_u(\zeta,\varrho)$ the mean of $u$ on $|h-\zeta|=\varrho$, we can thus write Green's formula as
\[
 2\pi\varrho\,\partial_{\varrho} M_u(\zeta,\varrho)=\int_{|h-\zeta|<\varrho}\Delta u\,\dd A
\]
provided $u$ is smooth on the closed disk. For $u=\log|h-\zeta|$ the left hand side equals $2\pi$ for every radius, although $\Delta u$ vanishes off $\zeta$. To recover the change of argument around the circle one must assign a mass to the center.

Such masses are automatically taken into account by the distributional Laplacian. For a locally integrable function $u$ and a smooth test function $\phi$ of compact support we define
\[
 \langle\mathcal L u,\phi\rangle=\int u\,\Delta\phi\,\dd A .
\]
Under a conformal change of coordinates the factors acquired by the Laplacian and the area element cancel. Thus $\mathcal L u$ is defined on the whole sphere and satisfies $\mathcal L u=(\Delta u)\,\dd A$ wherever $u$ is smooth. For $u=\log|h-\zeta|$ we apply Green's identity outside the disk $|h-\zeta|\le\epsilon$. The only contribution comes from the inner boundary and equals
\[
 \int_0^{2\pi}\left(\phi(\zeta+\epsilon e^{\ii\theta})
 -\epsilon\log\epsilon\,\frac{\partial}{\partial\epsilon}
                 \phi(\zeta+\epsilon e^{\ii\theta})\right)\dd\theta
 \longrightarrow 2\pi\phi(\zeta).
\]
Thus $(2\pi)^{-1}\mathcal L\log|h-\zeta|=\delta_\zeta$ on the plane, where $\delta_\zeta$ denotes the unit point mass at $\zeta$. A meromorphic function of order $k$ at $\zeta$ has the local factorization $(h-\zeta)^k\varphi_0(h)$ with $\varphi_0$ holomorphic and nonvanishing. Since $\log|\varphi_0|$ is harmonic, the normalized Laplacian of the logarithmic modulus has mass $k$ at $\zeta$, negative in the case of a pole.

In the vector case the same factorization accounts for common zeros of the components. There is, however, a further contribution even in the Euclidean metric, as one sees from the nowhere vanishing column $v(h)=(1,h)^t$. For this column
\[
 \frac1{2\pi}\mathcal L\log\norm v
 =\frac{\dd A}{\pi(1+|h|^2)^2}-\delta_\infty
 \qquad\text{on }\PP^1 .
\]
Indeed, differentiating $\tfrac12\log(1+|h|^2)$ yields the density in the finite plane. In the coordinate $z=1/h$ the same function becomes $-\log|z|+\tfrac12\log(1+|z|^2)$, accounting for the atom at infinity. The density has a simple geometric interpretation. Project $v'$ onto the orthogonal complement of the line $\mathbb{C} v$ and divide the squared norm of this projection by $\norm v^2$. We obtain
\[
 \frac{\|v'\|^2\|v\|^2-|v^*v'|^2}{\|v\|^4}
 =\frac1{(1+|h|^2)^2}.
\]
Thus the absolutely continuous part of the Laplacian measures the motion of the line spanned by the column. For the varying Hodge metric, differentiation of the metric itself introduces a third term which may have either sign.

To estimate the total variation it suffices to bound the negative contributions. Indeed, if $\mu=(2\pi)^{-1}\mathcal L u$ is a finite signed measure on the sphere, testing against the constant function $1$ shows that $\mu(\PP^1)=0$. The mutually singular positive measures in the Jordan decomposition $\mu=\mu^+-\mu^-$ therefore have equal mass, and their sum is the variation measure $|\mu|$. Suppose that a finite positive measure $\lambda$ satisfies $\mu+\lambda\ge0$. Then for every Borel set $B$,
\[
 \mu^-(B)=\sup_{E\subseteq B}(-\mu(E))\le\lambda(B),
 \qquad \norm\mu_{\rm TV}=|\mu|(\PP^1)=2\mu^-(\PP^1)\le2\lambda(\PP^1).
\]
The supremum is taken over Borel subsets of $B$. Moreover, the positive measure $\mu+\lambda$ has total mass $\lambda(\PP^1)$, so every nonnegative density dominated by this measure has integral at most $\lambda(\PP^1)$. We shall use a single inequality of this kind to estimate both the total variation of a Laplacian and the integral of a squared velocity.

\Needspace{7\baselineskip}\subsubsection{The turning of a function and its derivative}\label{prep:turn}

By the argument principle it is the net increment of the argument along a closed contour that counts the zeros of a holomorphic function. On each separate arc of the contour we shall estimate the \emph{total variation} of the argument. For a holomorphic germ $\varphi$ continued without zeros along a regular $C^2$ arc $\Gamma$ in the $h$-plane we denote this variation by
\[
 V_\Gamma(\varphi)=\operatorname{Var}_\Gamma\arg\varphi
 =\int_\Gamma\left|\operatorname{Im}\left(\frac{\varphi'}{\varphi}\,\dd h\right)\right|.
\]
Here we choose a continuous determination of the argument along the parametrization $h=h(\tau)$. Even if $\Gamma$ is a full circle, the final germ may differ from the initial one. The variation is additive with respect to subdivision of the arc, unchanged by passing to the reciprocal and subadditive with respect to products.

The complex Rolle inequality of Khovanskii and Yakovenko \cite[Theorem~1, (1.5)]{KY96} compares the turning of the radius vector of the image curve with that of its tangent. We measure variation in radians instead of turns and bound the difference of the endpoint angles by $\pi$. Thus, provided neither $\varphi$ nor $\varphi'$ vanishes on $\Gamma$,
\begin{equation}\label{var:dif}
 V_\Gamma(\varphi)\le V_\Gamma(\varphi')+\kappa(\Gamma)+\pi,\qquad
 \kappa(\Gamma)=\operatorname{Var}_\Gamma\arg\dot h .
\end{equation}
For a straight segment $\kappa(\Gamma)=0$, while for a circular arc it is the central angle.

To prove the inequality, write $\zeta(\tau)=\varphi(h(\tau))$ and choose continuous arguments $\phi=\arg\zeta$, $\theta=\arg\dot\zeta$. The smaller angle between the radius vector and the tangent is $\beta=\arccos(\cos(\theta-\phi))$. It is absolutely continuous, since $\xi\mapsto\arccos(\cos \xi)$ is piecewise linear with slopes $\pm1$. At the points where $\sin(\theta-\phi)\ne0$ we use $\dot\phi=|\dot\zeta|\sin(\theta-\phi)/|\zeta|$ to obtain
\[
 \dot\beta=\operatorname{sgn}(\sin(\theta-\phi))\,\dot\theta-|\dot\phi|
 \le |\dot\theta|-|\dot\phi|.
\]
At all other points $\dot\phi=0$ and $\beta$ takes one of its extreme values $0,\pi$. Thus $\dot\beta=0$ at every such interior point where it exists, and the inequality holds almost everywhere. Since $0\le\beta\le\pi$, the endpoint contribution on integration is at most $\pi$. Hence the total turning of the radius vector is bounded by the variation of $\theta$ plus $\pi$. Since $\dot\zeta=\varphi'(h)\dot h$, subadditivity proves \eqref{var:dif}.

\Needspace{13\baselineskip}\subsection{Tools for Step II. A loop and a cut in an annulus}\label{prep:two}\leavevmode\par

\Needspace{6\baselineskip}\subsubsection{A circle in the middle of an annulus}\label{sec:ann}

We shall compare the monodromy about a group of critical values with the geometry of an annulus separating them from the remaining ones. Consider an annulus of regular values
\[
 \mathcal A=\{h\in\mathbb{C}:R_1<|h-p|<R_2\}\subset U,\qquad
 p\in\R,\qquad 0<R_1<R_2<\infty .
\]
We shall need both the logarithmic width $w$ of the annulus and the number $c$ of critical values in the hole, counted without the point at infinity. In the notation
\[
 w=\log(R_2/R_1),\qquad
 c=\#\{\xi\in\Sigma:|\xi-p|\le R_1\},\qquad a=\min\{m,c\},
\]
the threshold for the two estimates of Section~\ref{step:two} will be $w=50a^2$. To see why a large width is advantageous, we use the coordinate $h=p+\sigma e^z$, $\sigma=\pm1$, on the covering strip
\[
 \mathcal S=\{z\in\mathbb{C}:\log R_1<\Re z<\log R_2\}.
\]
The real axis in $\mathcal S$ parametrizes the chosen ray. One positive turn in $\mathcal A$ lifts to a path joining two points of $\mathcal S$ that differ by $2\pi\ii$.

The circle $\Gamma_*=\{|h-p|=\sqrt{R_1R_2}\}$ is distinguished by the hyperbolic metric of the annulus \cite[Section~12.2]{BM}. Indeed, $\zeta=\exp(\ii\pi(z-\log R_1)/w)$ maps $\mathcal S$ conformally onto the upper half-plane, so the hyperbolic length element of $\mathcal A$ lifts to
\[
 \frac{|\dd\zeta|}{\Im\zeta}
 =\frac{\pi\,|\dd z|}{w\sin(\pi(\Re z-\log R_1)/w)}.
\]
Among the vertical segments of height $2\pi$, the shortest in this metric lie on the midline of the strip. Each projects to one turn around $\Gamma_*$. By Schwarz--Pick for the inclusion $\mathcal A\hookrightarrow U$,
\begin{equation}\label{ann:length}
 \int_{\Gamma_*}\rho(h)|\dd h|\le\frac{2\pi^2}{w}.
\end{equation}
Thus the wider the annulus, the less the Hodge norm can change under transport once around its middle circle.

\Needspace{6\baselineskip}\subsubsection{The rank of the variation}

We now account for the other parameter $a$. At a base point $h_*\in\Gamma_*$ positive continuation along $\Gamma_*$ acts by $M_{\rm aff}$ on $H_1(L_{h_*},\Z)$ and by $M_0$ on $H_1(\overline{L}_{h_*},\Z)$. We use the same symbols after complexification.

\Needspace{5\baselineskip}\begin{lemma}\label{ann:variation}
The subspace $W=\operatorname{im}(M_{\rm aff}-I)$ of complex affine homology has dimension at most $c$. The lattice
\[
 \Lambda=(M_0-I)\mathcal{H}_1(\overline{L}_{h_*},\Z)
\]
has rank at most $a$ and is preserved by $M_0$ and its inverse. Every eigenvalue of $M_0$ different from $1$ occurs on the complex span of $\Lambda$.
\end{lemma}

\begin{proof}
If $c=0$ the loop is contractible and there is nothing to prove. Otherwise, join $h_*$ to the enclosed critical values by simple paths inside the circle, disjoint except at $h_*$. Cutting along these paths, we express the boundary loop as a product of small positive circuits, brought to the base point along the paths and taken in boundary order.

For each critical value $\xi$ in the hole the corresponding operator $T_\xi$ differs from the identity by a map of rank at most one, even on affine homology. To see this, use Morse coordinates $\zeta_1\zeta_2=\tau=h-\xi$. The part of the nearby fiber inside a small bidisk is the annulus
\[
 |\tau|/\varepsilon<|\zeta_1|<\varepsilon,\qquad \zeta_2=\tau/\zeta_1 .
\]
The part of the compact curve left after removal of the neck, with the points at infinity marked, is smoothly trivial over a disk about $\xi$. Indeed, the lifts used in Section~\ref{prep:common} can be chosen there tangent to the boundary, keeping $\zeta_1$ fixed on the outer collar and $\zeta_2$ fixed on the inner one. As $\tau$ makes one turn, the argument of $\zeta_1$ changes by zero on the first collar and by $2\pi$ on the second. Interpolating between the collars produces a single Dehn twist. Each crossing of the neck adds a signed copy of the core circle to the transported curve. With $\kappa_\xi$ denoting the core transported back to the base fiber, this is the Picard--Lefschetz formula
\[
 (T_\xi-I)\gamma=\pm\langle\gamma,\kappa_\xi\rangle\,\kappa_\xi .
\]
The identity $B_1B_2-I=B_1(B_2-I)+(B_1-I)$ now bounds the rank of the variation of the product by the sum of the individual ranks. Hence $\dim_{\mathbb{C}}W\le c$.

By equivariance and surjectivity in \eqref{met:ses}, the complex span of $\Lambda$ equals $\iota_*W$. Its dimension is at most both $c$ and $m$. The same bound holds for the rank of $\Lambda$, since the defining matrix is integral. Since $M_0$ and $M_0^{-1}$ preserve integral homology and commute with $M_0-I$, both preserve $\Lambda$. On the quotient by $\iota_*W$ the operator $M_0$ induces the identity. This proves the last assertion.
\end{proof}

\Needspace{6\baselineskip}\subsubsection{The argument principle on a cut}

When choosing a circle by averaging we may avoid the zeros of the function under consideration. On the banks of a prescribed cut we no longer have this freedom. Fortunately, a zero on a bank enters the argument principle with half its multiplicity and with the favorable sign. In the following lemma $\mathcal R$ is an open rectangle, so that $\mathcal N_{\mathcal R}(\varphi)$ counts only its interior zeros.

\Needspace{5\baselineskip}\begin{lemma}\label{ann:indent}
Suppose $\varphi$ is holomorphic near $\overline{\mathcal R}$ and has no zeros on the closed vertical sides. For the positively oriented boundary,
\begin{equation}\label{ann:principal}
 \operatorname{pv}\!\int_{\partial\mathcal R}\dd\arg\varphi
 =2\pi\mathcal N_{\mathcal R}(\varphi)+
   \pi\!\!\sum_{\substack{\zeta\in\partial\mathcal R\\\varphi(\zeta)=0}}
        \operatorname{ord}_{\zeta}\varphi .
\end{equation}
The principal value is taken by symmetric deletion at the boundary zeros.
\end{lemma}

\begin{proof}
All such zeros lie in the interiors of the horizontal edges. Near one of order $v$, write $\varphi(z)=(z-\zeta)^v\psi(z)$ with $\psi(\zeta)\ne0$. The differential $v\,\dd z/(z-\zeta)$ is real on the straight edge. On the small clockwise semicircle that indents the contour into the rectangle, its imaginary part integrates to $-v\pi$, while the integral of $\psi'/\psi$ tends to zero with the radius. Applying the argument principle to the indented contour and moving these contributions to the right proves \eqref{ann:principal}.
\end{proof}

\Needspace{11\baselineskip}\subsection{Tools for Step III. Approximation and real ovals}\label{prep:three}

It remains to prepare for the passage from a generic Hamiltonian to an arbitrary one. We shall approximate the coefficients of the polynomial, although the objects we wish to follow are the individual ovals. The link between the two is a local assertion about a tube around a regular oval. In particular, we need impose no condition on the rest of its level curve.

\Needspace{5\baselineskip}\begin{lemma}\label{lem:ultradense}
Every real polynomial of degree at most $d$ is a coefficientwise limit of real ultra-Morse polynomials of degree $d$.
\end{lemma}
\begin{proof}
We first require that the leading binary form of degree $d$ have nonzero discriminant and that the homogenizations of
\[
 H_x,\qquad H_y,\qquad \det\operatorname{Hess}H
\]
have no common projective zero. The second condition is the nonvanishing of a resultant. The polynomial $x^d-dx+y^d-dy$, whose critical points satisfy $x^n=y^n=1$, meets both requirements. The discriminant and the resultant are therefore simultaneously nonzero on a dense open subset of the real coefficient space, which in particular meets every neighborhood of a polynomial of smaller degree.

We can now separate any coincident critical values by a linear perturbation. A real linear form $\ell$ separates the $D$ complex critical points provided that its coefficients avoid finitely many proper real subspaces. Each critical point $\zeta$ continues analytically to a critical point $\zeta(\tau)$ of $H+\tau\ell$, and stationarity at $\zeta$ implies
\[
 \left.\frac{\dd}{\dd\tau}(H+\tau\ell)(\zeta(\tau))\right|_{\tau=0}
 =\ell(\zeta).
\]
Thus distinct critical points with the same value acquire different values already to first order in $\tau$. For all sufficiently small nonzero real $\tau$ the $D$ continued points have distinct values, and the intersection number computed in Section~\ref{prep:common} leaves no room for further critical points.
\end{proof}

\Needspace{5\baselineskip}\begin{lemma}\label{lem:ovalgraph}
Write $H_\lambda$ for the polynomial with coefficient vector $\lambda$ and suppose that $\gamma$ is a regular oval of $H_{\lambda_0}=t$. With $\omega$ fixed, the period along $\gamma$ extends to a jointly holomorphic function $I_{\gamma,\lambda}(h)$ near $(\lambda_0,t)$ in complex coefficient and energy space. For real parameters this is the period of a nearby regular oval. The assertion requires no regularity away from $\gamma$ on the original level.
\end{lemma}
\begin{proof}
With $H=H_{\lambda_0}$ we parametrize $\gamma$ once by rescaled Hamiltonian time $\theta$ of period $2\pi$. The resulting map $X(\theta)$ is real analytic. A transverse coordinate $v$ can be chosen so that the first-order change of energy is exactly $v$. Indeed, for
\[
 \Upsilon(\theta,v)=X(\theta)+v\,\frac{\nabla H(X(\theta))}{|\nabla H(X(\theta))|^2}
 \quad\text{one has}\quad
 \partial_v(H\circ\Upsilon)(\theta,0)=1.
\]
The tangent and normal vectors are independent at $v=0$, so compactness and embeddedness make $\Upsilon$ injective on a sufficiently thin real cylinder.

When we complexify a short arc of the parametrization, the denominator is continued as the sum of the squares of the two partial derivatives. By the holomorphic implicit function theorem we may solve
$H_\lambda(\Upsilon(\theta,v))=h$ for $v$ near zero. Compactness permits a common parameter neighborhood, and uniqueness on overlapping arcs makes the solution periodic in $\theta$. The path
\[
 X_{\lambda,h}(\theta)=\Upsilon\bigl(\theta,v(\theta,\lambda,h)\bigr)
\]
stays in the smooth part of the level since the transverse derivative remains nonzero. For real parameters uniqueness makes the solution real. Its graph, being open in the real level by transversality and closed by compactness, is a regular oval. The integral
\[
 I_{\gamma,\lambda}(h)=\int_0^{2\pi}
 \omega_{X_{\lambda,h}(\theta)}
 \bigl(\partial_\theta X_{\lambda,h}(\theta)\bigr)\,\dd\theta
\]
is holomorphic by differentiation under the integral sign. At ordinary values the continuous family of closed paths represents a flat homology class locally, so its integral is a branch of the period there.
\end{proof}

The preceding lemma deals with one oval at a time. To sum the estimates over an interval of ordinary values, we also need to know how many families of ovals there can be.

\Needspace{5\baselineskip}\begin{lemma}\label{lem:ovalfamilies}
Over a compact real interval of ordinary values of a real ultra-Morse polynomial there are at most $g+1$ families of regular ovals. Each oriented family determines a single branch of its period on any simply connected region of ordinary values containing the interval.
\end{lemma}
\begin{proof}
Over a slightly larger real interval, lift the unit vector in the energy direction to the compactified real family, tangentially to the real sections at infinity as in Section~\ref{prep:common}. Properness ensures that its flow identifies the fibers with their marked points throughout the given interval. Deleting these points cuts every circle that meets infinity into open arcs. The remaining circles are exactly the affine ovals. We may thus count families on any one fiber.

We recall a short proof of Harnack's inequality in this setting. Consider the quotient $\mathcal Q_h$ of $\overline{L}_h$ by complex conjugation. This is a connected surface with one boundary circle for each of the $k$ real components. A triangulation respecting the boundary lifts twice over the interior and once over the boundary, so
\[
 2-2g=\chi_{\rm top}(\overline{L}_h)=2\chi_{\rm top}(\mathcal Q_h)-\chi_{\rm top}(\partial\mathcal Q_h)
 =2\chi_{\rm top}(\mathcal Q_h).
\]
Capping the $k$ boundary circles produces a connected closed surface with Euler characteristic $1-g+k\le2$. This proves $k\le g+1$. Finally the homology class of an oriented family is flat on the interval and extends by transport independently of the path in the simply connected region.
\end{proof}

\Needspace{17\baselineskip}\section{Proof of the main theorem}\label{sec:proof}

Section~\ref{real:var} settles the quadratic case. We henceforth assume that $n\ge2$ and consider an ultra-Morse polynomial of degree $d$. In the last step of the proof we shall need estimates for the number of zeros in complex neighborhoods of two types. In a disk the branch under consideration may extend holomorphically across an exceptional value of the polynomial. The estimate \eqref{var:disk} applies in this case as well. In an annulus we allow the branch to change upon continuation around the hole, a possibility taken into account in \eqref{eq:rank}.

\subsection{Step I. From periods to variation of argument}\label{step:one}

To apply the argument principle we shall have to choose both a contour in the energy plane and a basis of periods along the contour. We first derive a global estimate which will guide both choices.

\Needspace{7\baselineskip}\subsubsection{The energy of the exterior products}\label{sec:energy}

Wherever $F_j$ is different from zero, we can select a nonvanishing Wronskian among its coordinates. There is, however, no reason for this Wronskian to remain large in comparison with $\norm{F_j}_{G_j}$ as we continue along a contour. Indeed, the line $\mathbb{C} F_j$ may come arbitrarily close to the kernel of the flat covector defining the coordinate. Thus the length of the arc on which we can use the same covector will depend on how rapidly this line moves.

For $1\le j\le r$ and $F_j\ne0$, denote by $\Pi_j$ the orthogonal projection onto $\mathbb{C} F_j$ with respect to $G_j$. We measure the size of the section and the speed of the line by
\[
 u_j=\log\norm{F_j}_{G_j},\qquad
 e_j=\frac{\norm{(1-\Pi_j)(F_j'+\Theta_jF_j)}_{G_j}}{\norm{F_j}_{G_j}} .
\]
Here $\Theta_jF_j$ accounts for the variation of the metric. If we multiply $F_j$ by a nowhere vanishing holomorphic function, the term involving the derivative of this function disappears under the projection $1-\Pi_j$, and the factor itself cancels in the quotient defining $e_j$. Both $u_j$ and $e_j$ are independent of the choice of a flat basis.

In changing the independent variable to $z$ we keep the section $F_j$ formed in \eqref{met:jets} with the original $h$-derivatives. Its covariant derivative then acquires the factor $\dd h/\dd z$. Consequently the area element $e_j^2\,\dd A$ is intrinsic. We call its integral the energy of the line.

An estimate for the energy will enable us to select contours along which the line travels a bounded distance. Even if the line is fixed, however, the argument of a scalar factor of $F_j$ may vary arbitrarily fast. For this reason we also estimate the total variation of the Laplacian of $u_j$.

\Needspace{5\baselineskip}\begin{proposition}\label{prop:mass}
The functions $u_j$ are locally integrable on $\PP^1$. Their normalized Laplacians $\mu_j=(2\pi)^{-1}\mathcal L u_j$ are finite signed measures of total mass zero. For
\[
 E_s=\frac{Dm(m+1)}2+\frac{(D-1)m^2}4+Dms
\]
we have the estimates
\begin{equation}\label{met:mass}
 \sum_{j=1}^r\int_U e_j^2\,\dd A\le\pi E_s,\qquad
 \sum_{j=1}^r\norm{\mu_j}_{\rm TV}\le 2E_s .
\end{equation}
\end{proposition}

\begin{proof}
\emph{At regular values.}
We first compute the Laplacian away from the zeros of $F_j$. With the abbreviations $\mathfrak b=F_j^*G_jF_j$ and $v=F_j'+\Theta_jF_j$, we obtain by holomorphy of $F_j$ and the identity $\partial_hG_j=G_j\Theta_j$
\[
 \mathfrak b_h=F_j^*G_jv,\qquad
 \mathfrak b_{h\bar h}=v^*G_jv+F_j^*G_j(\partial_{\bar h}\Theta_j)F_j .
\]
The orthogonal projection of $v$ onto $\mathbb{C} F_j$ is a multiple of $F_j$ with coefficient
\begin{equation}\label{met:der}
 2\partial_h u_j=\frac{\mathfrak b_h}{\mathfrak b}
 =\frac{F_j^*G_j(F_j'+\Theta_jF_j)}{F_j^*G_jF_j}.
\end{equation}
In the mixed derivative of $\log\mathfrak b$ the contribution of the component of $v$ along the line cancels out. Indeed,
\[
 \partial_{\bar h}\partial_h\log\mathfrak b
 =\frac{\mathfrak b_{h\bar h}}{\mathfrak b}-\frac{|\mathfrak b_h|^2}{\mathfrak b^2}
 =e_j^2+\frac{F_j^*G_j(\partial_{\bar h}\Theta_j)F_j}{\mathfrak b}.
\]
This is the familiar curvature formula for a holomorphic line subbundle of a Hermitian bundle (see \cite[(1.1) and (5.11)]{GK} for the general relation between curvature and the number of zeros). Recalling that $u_j=\tfrac12\log\mathfrak b$ and estimating the last term by Lemma~\ref{lem:metric}, we obtain
\begin{equation}\label{met:lap}
 2e_j^2-m_j\rho^2\le\Delta u_j\le 2e_j^2+m_j\rho^2
 \qquad(F_j\ne0).
\end{equation}
Now suppose that the coordinates of $F_j$ have a common zero of order $k$ in $U$. In a local coordinate centered at this point we can write $F_j=z^k\widetilde F_j$, where $\widetilde F_j(0)\ne0$. Since $1-\Pi_j$ annihilates the term arising from differentiation of the scalar factor, $e_j^2$ extends smoothly across the zero. The corresponding summand $k\log|z|$ of $u_j$ contributes the atom $k\delta_0$ to $\mu_j$. Since this atom is positive, the lower bound in \eqref{met:lap} extends to all of $U$ as an inequality of measures
\[
 \mu_j+\frac{m_j}{2\pi}\rho^2\,\dd A\ \ge\ \frac{e_j^2}{\pi}\,\dd A
 \qquad\text{on }U .
\]

\emph{At a puncture.}
To use \eqref{met:finite} and \eqref{met:decay} we must pass from estimates for the coordinates of $F_j$ in a flat basis to an estimate for its Hodge norm. We therefore examine the growth of the norms of the basis vectors as we approach $\xi\in\Sigma\cup\{\infty\}$. In the local coordinate $z=h-\xi$ for $\xi$ finite and $z=1/h$ otherwise, choose a punctured disk $0<|z|<R$ contained in $U$. By the Schwarz--Pick lemma for the inclusion of this disk in $U$, the hyperbolic density of $U$ in the $z$-coordinate satisfies
\[
 \rho(z)\le\frac1{\varrho\log(R/\varrho)},\qquad \varrho=|z|.
\]
Indeed, the expression on the right is the hyperbolic density of the punctured disk. On its upper half-plane covering $z=R\exp(\ii\zeta)$ the height is $\log(R/\varrho)$ and $|\dd\zeta|=|\dd z|/\varrho$. Integrating \eqref{met:metric} along a radius from $\varrho_1$ to $\varrho<\varrho_1$, we see that the logarithm of the norm of a nonzero flat vector increases by at most
\[
 \frac{m_j}2\int_{\varrho}^{\varrho_1}\frac{\dd\tau}{\tau\log(R/\tau)}
 =\frac{m_j}2\log\frac{\log(R/\varrho)}{\log(R/\varrho_1)} .
\]
Thus, although the hyperbolic distance to the puncture is infinite, the norm grows at most as a power of $\log(R/\varrho)$. In particular, passage to the Hodge norm does not alter the exponent of $\varrho$ in the coordinate estimates.

The estimate is uniform in the argument of $z$. Indeed, on the covering we can choose a flat basis over a closed interval of arguments of length $2\pi$. At radius $\varrho_1$ the norms of the basis vectors are bounded by compactness. Applying the triangle inequality to the expansion of $F_j$ in this basis, we deduce from \eqref{met:finite} and \eqref{met:decay} that
\[
 \begin{gathered}
 u_j\le-\beta_\xi\log \varrho+(1+m_j/2)\psi(z)+O(1),\qquad
 \psi(z)=\log\log(R/\varrho),\\
 \beta_\xi=j+s\quad(\xi\in\Sigma),\qquad \beta_\infty=0 .
 \end{gathered}
\]
Since $u_j$ is single-valued, the estimate holds throughout the punctured disk near zero.

To estimate the atom at $\xi$ we cannot simply differentiate an upper bound for the circular means of $u_j$. We shall use the lower bound for the Laplacian together with the different behavior of $\log \varrho$ and $\psi$ at the puncture. Whereas $\varrho(\log \varrho)'=1$, we have
\[
 \varrho\psi'(\varrho)=-\frac1{\log(R/\varrho)}\longrightarrow0,\qquad
 \mathcal L\psi=-\frac{\dd A}{\varrho^2\log^2(R/\varrho)} .
\]
The second identity holds in the sense of distributions even at the origin. The integral of the absolute value of the density over $|z|<\varrho_1$ is $2\pi/\log(R/\varrho_1)$. Moreover, both terms on the inner circle in Green's formula tend to zero, since $\varrho\psi(\varrho)$ and $\varrho\psi'(\varrho)$ tend to zero. Thus the Laplacian of $\psi$ has no atom at the puncture.

We may consequently subtract a multiple of $\psi$ to compensate for the negative curvature term without affecting the point mass. More precisely, the function
\[
 v_j=u_j+\beta_\xi\log|z|-(m_j+1)\psi
\]
satisfies, in the punctured $z$-disk,
\[
 \mathcal L v_j\ge
 \left(2e_j^2+\frac1{\varrho^2\log^2(R/\varrho)}\right)\dd A .
\]
In particular $v_j$ is subharmonic, and since $m_j+1\ge1+m_j/2$, it is bounded above near the origin. Its upper limit at the origin defines a subharmonic extension. To verify this, take a smaller disk containing the origin and a harmonic function majorizing $v_j$ on its boundary. For each $\epsilon>0$ the same function majorizes $v_j+\epsilon\log(|z|/R)$ also on a sufficiently small circle about the origin. The assertion follows by the maximum principle on the intervening region and passage to the limit as $\epsilon\downarrow0$.

The extended function is locally integrable and its Laplacian is a locally finite positive measure \cite{Ransford}. Restoring the two terms removed from $u_j$, we conclude that $\mu_j$ is locally finite at $\xi$ and that
\[
 \mu_j(\{\xi\})=\frac1{2\pi}(\mathcal L v_j)(\{0\})-\beta_\xi\ge-\beta_\xi .
\]

\emph{Summation on the sphere.}
By compactness $\mu_j$ is finite, and by Section~\ref{sec:potential} its total mass is zero. We majorize its negative part by the positive measure
\[
 \lambda_j^{\,0}=\frac{m_j}{2\pi}\rho^2\,\dd A
                 +(j+s)\sum_{\xi\in\Sigma}\delta_\xi
\]
The first term accounts for the variation of the Hodge metric and the second for the possible growth at the nodes. No correction is needed at infinity, where the atom is nonnegative. Extending the densities on $U$ by zero at the punctures, we see that $\mu_j+\lambda_j^{\,0}$ dominates $e_j^2\,\dd A/\pi$ on the entire sphere. By the two measure estimates of Section~\ref{sec:potential} and the area formula \eqref{met:area},
\[
 \max\left\{\frac1\pi\int_U e_j^2\,\dd A,\ \frac12\norm{\mu_j}_{\rm TV}\right\}
 \le\lambda_j^{\,0}(\PP^1)=D(j+s)+(D-1)m_j.
\]
To prove both inequalities in \eqref{met:mass} it remains to sum the right hand side up to $m$, observing that $r\le m=2g$ and $\sum_{j=1}^m\min(j,m-j)=g^2$.
\end{proof}

\Needspace{7\baselineskip}\subsubsection{From the Laplacian to the variation of argument}\label{sec:arg}

A zero of a prescribed component of $Y$ may leave no trace in $\mu_1$. Recall the elementary example $v=(1,h)^t$ of Section~\ref{sec:potential}. For any $\zeta\in\mathbb{C}$ the linear combination $v_2-\zeta v_1$ vanishes at $h=\zeta$, although $\log\|v\|$ is smooth there. In our case the $q$th derivative of the period in question is precisely such a linear functional of $Y$. To estimate its variation of argument we shall eliminate the coefficients of the functional, choosing an auxiliary family of functionals separately on each sufficiently short arc.

How short an arc is needed for this purpose? We must control the motion of all the lines simultaneously in a flat frame. By definition, the length of the component of $F_j'+\Theta_jF_j$ perpendicular to $F_j$, divided by $\|F_j\|_{G_j}$, equals $e_j$. Replacing the covariant derivative by $F_j'$ increases this quotient by at most $\|\Theta_j\|_{G_j}\le m_j\rho$. Since $m_j\le g$, a common length element $S\,|\dd h|$ for all the lines can be defined by
\[
 \mathfrak e=\Big(\sum_{j=1}^r e_j^2\Big)^{1/2},\qquad
 S=\mathfrak e+g\rho,\qquad L(\Gamma)=\int_\Gamma S\,|\dd h|
\]
Indeed, $e_j+m_j\rho\le S$ for every $j$. For $r=0$ we take the empty sum to be zero. The triangle inequality in $L^2$, together with \eqref{met:area} and \eqref{met:mass}, bounds the norm of the density as follows,
\begin{equation}\label{var:L2}
 \|S\|_{L^2(\mathbb{C},\dd A)}\le\sqrt\pi K_s,\qquad
 K_s=\sqrt{E_s}+g\sqrt{2(D-1)}<\tfrac85 n(m+s).
\end{equation}
For the numerical estimate we begin with the case $s=0$, in which
\[
 \frac{K_0}{nm}
 =\sqrt{\frac34+\frac1{2m}-\frac1{4D}}+\sqrt{\frac{D-1}{2D}} .
\]
For $n=2,3$ the respective values are $(\sqrt{15}+\sqrt6)/4$ and $(\sqrt{29}+4)/6$. For $n\ge4$ the sum does not exceed $\sqrt{19/24}+1/\sqrt2<8/5$. To pass to arbitrary $s$, observe that $E_s-E_0=Dms$ and $E_0\ge3Dm^2/4$. Hence $K_s-K_0\le Dms/(2\sqrt{E_0})\le ns/\sqrt3$.

We shall use this area estimate to select contours of bounded $L$-length by averaging. It remains to estimate the contribution to the variation of argument from the component along $F_j$. Its coefficient $2\partial_h u_j$ in \eqref{met:der} reduces in the scalar case with the Euclidean metric to the familiar logarithmic derivative $2\partial_h\log|\varphi|=\varphi'/\varphi$.

Here the global character of Proposition~\ref{prop:mass} is essential. For example, multiplication of a fixed nonzero vector by $\exp(\ii B h)$, $B>0$, leaves the line fixed and adds to the logarithm of the norm a harmonic function $-B\operatorname{Im}h$. The Laplacian in the finite plane is unchanged, although the argument of the scalar factor increases by $B$ on $[0,1]$. The added function, however, is singular at infinity. By including infinity in our estimates we can recover $\alpha_{u_j}$ from $\mu_j$ alone, since the only harmonic functions on the sphere are the constants.

Throughout the following discussion $\Gamma\subset U$ denotes a compact straight segment or a circular arc of angle at most $2\pi$, traversed once and disjoint from the zeros of all the $F_j$.

\Needspace{5\baselineskip}\begin{lemma}\label{var:pot}
On any such arc $\Gamma$ we have
\[
 \int_\Gamma|\operatorname{Im}(2\partial_h u_j\,\dd h)|
       \le \pi\|\mu_j\|_{\rm TV},\qquad
 \sum_{j=1}^r\int_\Gamma|\operatorname{Im}(2\partial_h u_j\,\dd h)|
       \le 2\pi E_s .
\]
\end{lemma}
\begin{proof}
We write $u=u_j$ and $\mu=\mu_j$. In constructing a logarithmic potential on the sphere one has to compensate for the unit mass at the pole of the kernel, since the total mass of a Laplacian is zero. This is conveniently done by taking the logarithm of the normalized chordal distance
\[
 [h,\zeta]=\frac{|h-\zeta|}{\sqrt{1+|h|^2}\sqrt{1+|\zeta|^2}},
 \qquad [h,\infty]=\frac{1}{\sqrt{1+|h|^2}} .
\]
Indeed, as in Section~\ref{sec:potential},
\[
 \frac1{2\pi}\mathcal L_h\log[h,\zeta]=\delta_\zeta-\dd\nu,\qquad
 \dd\nu=\frac{\dd A(h)}{\pi(1+|h|^2)^2}.
\]
In the chart $z=1/h$ the singular term $\log|z|$ at the origin occurs precisely when $\zeta=\infty$. The kernel is integrable with respect to $\dd\nu$, and by rotational invariance its $L^1(\dd\nu)$ norm is independent of $\zeta$. We can thus integrate the distributional identity against $\mu$, interchanging the integrals by Fubini's theorem. The term involving $\dd\nu$ disappears, since $\mu(\PP^1)=0$. It follows that the potential $\int_{\PP^1}\log[h,\zeta]\,\dd\mu(\zeta)$ differs from $u$ by a distribution with zero Laplacian, hence by a constant in view of Weyl's lemma and compactness (cf.~\cite{Ransford}).

On applying $2\partial_h$ to the kernel we obtain the same summand $-\bar h/(1+|h|^2)$ for all $\zeta$, including $\infty$. Again this summand integrates to zero, and we are left with the formula
\begin{equation}\label{var:kernel}
 2\partial_h u(h)=\int_{\mathbb{C}}\frac{\dd\mu(\zeta)}{h-\zeta}.
\end{equation}
The local integrability of $1/|h|$ justifies this differentiation in the sense of distributions. For integration along an arc, however, an identity valid almost everywhere with respect to area would be of little use. We therefore verify that \eqref{var:kernel} holds pointwise near $\Gamma$.

Indeed, $\mu$ has a smooth density in a neighborhood of $\Gamma$. Using a smooth cutoff we decompose $\mu$ into a smooth density of compact support and a measure supported away from $\Gamma$. The first contribution to the integral is the convolution of a smooth function of compact support with a locally integrable kernel. In the second the kernel is uniformly bounded near $\Gamma$. Thus the right hand side is continuous there. The same argument bounds $\int_\mathbb{C} |h-\zeta|^{-1}\dd|\mu|(\zeta)$ uniformly on $\Gamma$, allowing us to interchange the integrals below.

For an estimate uniform in the periods it is important to take the imaginary part before taking absolute values. Indeed, as $\zeta=\ii\beta$ approaches the origin the integral of $|\dd h|/|h-\zeta|$ over $[-1,1]$ tends to infinity, while the angle subtended by the segment at $\zeta$ is at most $\pi$. More generally, by a translation and a rotation we may arrange that $h=\tau\in\R$ along a given segment. For $\zeta=\alpha+\ii\beta$ the differential
\[
 \left|\operatorname{Im}\frac{\dd h}{h-\zeta}\right|
   =\frac{|\beta|\,|\dd \tau|}{(\tau-\alpha)^2+\beta^2}
\]
has integral $\pi$ over the entire line if $\beta\ne0$ and vanishes away from $\zeta$ otherwise. Since $|\mu|(\Gamma)=0$, it follows that
\[
 \int_\Gamma|\alpha_u|
 \le\int_{\mathbb{C}}\!\left(\int_\Gamma
        \left|\operatorname{Im}\frac{\dd h}{h-\zeta}\right|\right)\dd|\mu|(\zeta)
 \le\pi|\mu|(\mathbb{C}) .
\]

The same argument applied to a circle would already require a factor $2\pi$ for a pole at its center. To retain the factor $\pi$ we shall use the cancellation between the positive and negative parts of the measure. Parametrizing the circle by $h=\zeta_0+R e^{\ii\theta}$ and computing the real part of $(h-\zeta_0)/(h-\zeta)$, we find
\[
 \operatorname{Im}\frac{\dd h}{h-\zeta}
   =\frac12\left(1+\frac{R^2-|\zeta-\zeta_0|^2}{|h-\zeta|^2}\right)\dd\theta .
\]
If $\ell=|\zeta-\zeta_0|\ne R$, the absolute value of the fraction in parentheses coincides, up to a shift of the angular coordinate, with the Poisson kernel
\[
 \frac{1-\tau^2}{1-2\tau\cos\theta+\tau^2}
   =\Re\frac{1+\tau e^{\ii\theta}}{1-\tau e^{\ii\theta}},
 \qquad \tau=\min(\ell/R,R/\ell)
\]
where we take $\tau=0$ at the center. By the mean value property its integral over a full turn is $2\pi$. For $\ell=R$ the fraction vanishes except at $\zeta$. As for the constant term, we first integrate it against the \emph{signed} measure and only then take its absolute value. Thus
\[
 \int_\Gamma|\alpha_u|\le
 \pi|\mu(\mathbb{C})|+\pi|\mu|(\mathbb{C})
    =\pi|\mu|(\{\infty\})+\pi|\mu|(\mathbb{C})=\pi\|\mu\|_{\rm TV}.
\]
The example $u=\log|h-\zeta_0|$ shows why the atom at infinity must be included. On the full circle the integral on the left equals $2\pi$, and $\mu=\delta_{\zeta_0}-\delta_\infty$. The second assertion of the lemma follows on summing over $j$ and applying \eqref{met:mass}.
\end{proof}

\Needspace{7\baselineskip}\subsubsection{A choice of Wronskians on each short arc}\label{sec:divide}

We have so far estimated quantities attached to the exterior products $F_j$ without singling out any one period. To pass to an arbitrary $f\in\V$ we use successive divisions and differentiations, as in P\'olya's factorization \cite{Polya}. For a linear combination of the first two members of an ordered basis of $\V^{(q)}$, one such operation eliminates the first coefficient. Indeed,
\[
 \left(\frac{\alpha_1\psi_1+\alpha_2\psi_2}{\psi_1}\right)'
       =\alpha_2\frac{W(\psi_1,\psi_2)}{\psi_1^2}.
\]
For a combination of three functions the next divisor is $W(\psi_1,\psi_2)/\psi_1^2$. Continuing in this way, we encounter the Wronskians of all initial segments of the ordered basis. The difficulty is that a particular minor of $F_j$ may be arbitrarily small even when $F_j$ has large norm. We must therefore choose the basis with some care.

Assume that $r>0$. On an arc $\Gamma$ as in Lemma~\ref{var:pot}, disjoint from the zeros of all the $F_j$, mark off successive subarcs of $L$-length one half, allowing the last one to be shorter. The subarcs $\eta$ and their number $J_\Gamma$ satisfy
\[
 L(\eta)\le\tfrac12,\qquad J_\Gamma\le 2L(\Gamma)+1.
\]
At the initial point of each subarc a single orthonormal frame will realize the norms of all exterior products simultaneously. We shall see that the restriction on $L$-length keeps both the motion of the lines $\mathbb{C} F_j$ and the change of the metric sufficiently small for this frame to serve throughout the subarc.

\Needspace{5\baselineskip}\paragraph*{\textit{A frame adapted to a flag.}}
At the initial point $h_0$ of $\eta$ the vectors $Y,Y',\ldots,Y^{(r-1)}$ are linearly independent, since $F_r(h_0)\ne0$. We orthogonalize them in this order by the Gram--Schmidt procedure in the Hodge metric, normalize them and complete the resulting system to an orthonormal basis. The first $r$ members $\lambda_i$ of the dual basis are then continued along $\eta$ by flat transport. With the notation
\[
 \psi_i=\lambda_iY,\qquad \lambda^{[j]}=\lambda_1\wedge\cdots\wedge\lambda_j,
\]
we can write the Wronskians in question as
\[
 W_j=W(\psi_1,\ldots,\psi_j)=\lambda^{[j]}F_j,\qquad W_0=1 .
\]
The rows of the determinant are indexed by the orders of differentiation $0,\ldots,j-1$. It is important that we orthogonalize only at $h_0$. Indeed, the covectors thus continued are constant in a flat frame, whence $\psi_i^{(k)}=\lambda_iY^{(k)}$ and the determinants are holomorphic.

To compare norms at different points we use flat coordinates, writing $\|\cdot\|_0$ for the norm defined by $G_j(h_0)$ and $\|\cdot\|_h$ for the varying norm. At $h_0$ the first $j$ vectors of our orthonormal basis span the same subspace as $Y,\ldots,Y^{(j-1)}$. Consequently $\|\lambda^{[j]}\|_0^*=1$ and $|W_j(h_0)|=\|F_j(h_0)\|_0$. For a fixed nonzero vector $v$ we have by \eqref{met:metric}
\[
 \left|\log\frac{\|v\|_h}{\|v\|_0}\right|
 \le\tfrac12\int_\eta m_j\rho\,|\dd h|\le\tfrac14.
\]
The comparison extends to covectors by taking the supremum over $v\ne0$ in the definition of the dual norm.

\Needspace{5\baselineskip}\paragraph*{\textit{How far the line can move.}}
By orthogonal projection, the distance in the varying metric from $F_j'+\Theta_jF_j$ to the line spanned by $F_j$ is the norm of its perpendicular component. In other words,
\[
 \inf_{\zeta\in\mathbb{C}}\frac{\|F_j'+\Theta_jF_j-\zeta F_j\|_h}{\|F_j\|_h}=e_j .
\]
Omitting the summand $\Theta_jF_j$ can increase the infimum by at most $\|\Theta_j\|_h$. In passing to the initial norm we incur a factor of at most $\exp(1/4)$ twice, once for the numerator and once for the reciprocal of the denominator. Hence
\[
 \inf_{\zeta\in\mathbb{C}}\frac{\|F_j'-\zeta F_j\|_0}{\|F_j\|_0}
 \le \exp(1/2)\,(e_j+\|\Theta_j\|_h)
 \le \exp(1/2)\,S .
\]

To interpret the infimum on the left as the speed of the line in the initial metric, consider the unit vector $v=F_j/\|F_j\|_0$ along $h=h(\tau)$. Since $\|v\|_0=1$, the projection of $\dot v$ onto $\mathbb{C} v$ is of the form $\ii\beta v$ with $\beta$ real. The change of phase
\[
 \widetilde v(\tau)=\exp\left(-\ii\int_{\tau_0}^{\tau}\beta(\xi)\,\dd\xi\right)v(\tau)
\]
eliminates this component of the velocity. Since differentiating the normalizing factor contributes only a multiple of $F_j$, we obtain
\[
 \|\dot{\widetilde v}\|_0=|\dot h|\inf_{\zeta\in\mathbb{C}}
                \frac{\|F_j'-\zeta F_j\|_0}{\|F_j\|_0}.
\]
The length of the path on the unit sphere of the underlying real space bounds from above the angle between $\widetilde v(\tau_0)$ and $\widetilde v(\tau)$. This angle can only decrease if we replace the real part of the Hermitian inner product by its absolute value. Since the initial vector represents $\lambda^{[j]}$ up to a phase, we conclude that
\[
 \arccos\frac{|\lambda^{[j]}F_j(h)|}{\|F_j(h)\|_0}
 \le \exp(1/2)L(\eta)\le \frac{\exp(1/2)}2 < \frac\pi2 .
\]
Thus all the $W_j$ are nonzero throughout $\eta$. In particular, $W_r\ne0$ implies that $\psi_1,\ldots,\psi_r$ form a basis of $\V^{(q)}$. Returning to the varying metric, we obtain the estimate
\[
 \frac{\|\lambda^{[j]}\|_h^*\,\|F_j\|_h}{|\lambda^{[j]}F_j|}
 \le\frac{\exp(1/2)}{\cos(\exp(1/2)/2)}<\frac52,
\]
where we have used $\exp(1/2)<33/20$ and $\cos(33/40)>2/3$.

\Needspace{5\baselineskip}\paragraph*{\textit{Summation over the original arc.}}
We can now compare the logarithmic derivative of each Wronskian with the coefficient in \eqref{met:der}. In the varying metric we have the orthogonal decomposition
\[
 F_j'+\Theta_jF_j=(2\partial_hu_j)F_j+B_j,\qquad
 B_j\perp F_j,\qquad \|B_j\|_h=e_j\|F_j\|_h .
\]
Since $\lambda^{[j]}$ is flat, we can apply it to this identity and divide by $W_j$ to obtain
\[
 \left|\frac{W_j'}{W_j}-2\partial_hu_j\right|
 =\left|\frac{\lambda^{[j]}(B_j-\Theta_jF_j)}{\lambda^{[j]}F_j}\right|
 \le \tfrac52(e_j+m_j\rho).
\]
It follows that the differential of the argument of the minor differs from $\operatorname{Im}(2\partial_hu_j\,\dd h)$ by at most $\tfrac52(e_j+m_j\rho)|\dd h|$. The minor itself may change at each point of subdivision. The differential with which we compare it, however, is the same on all the pieces. We can therefore add the integrals of its absolute value \emph{before} applying Lemma~\ref{var:pot}, so that the mass estimate enters only once for the original arc.

For the sum of the errors we have, by the Cauchy--Schwarz inequality and the identity $\sum_{j=1}^m m_j=g^2$,
\[
 \sum_{j=1}^r(e_j+m_j\rho)
 \le\sqrt m\,\mathfrak e+g^2\rho\le b_* S,\qquad b_*=\max(\sqrt m,g).
\]
Writing a second subscript to indicate the choice of frame on each piece, we arrive at
\begin{equation}\label{var:wr}
 \sum_{\eta}\sum_{j=1}^r V_\eta(W_{j,\eta})
     \le 2\pi E_s+\tfrac52 b_* L(\Gamma).
\end{equation}

\Needspace{7\baselineskip}\subsubsection{Elimination of the coefficients}

\Needspace{5\baselineskip}\begin{proposition}\label{var:variation}
Suppose that $\Gamma\subset U$ is a compact straight segment or a circular arc of angle at most $2\pi$, traversed once and disjoint from the zeros of all the $F_j$. Then for every branch $f\in\V$ nonvanishing along $\Gamma$ we have
\begin{equation}\label{var:arg}
 \frac{V_\Gamma(f)}{\pi}
       \le C_s+\frac{18}{5}mL(\Gamma),\qquad
 C_s=8E_s+3(m+q-1)=C_0+(8Dm+3)s .
\end{equation}
\end{proposition}

\begin{proof}
Assume first that $r>0$ and fix the basis constructed above on a subarc $\eta$. Consider for a moment the case $r\ge2$ and a combination $\varphi=\alpha_1 \psi_1+\alpha_2 \psi_2$ with $\alpha_2\ne0$, nonvanishing on $\eta$. Applying \eqref{var:dif} to the quotient and using the formula for $(\varphi/\psi_1)'$, we obtain
\[
 V_\eta(\varphi)\le 3V_\eta(W_1)+V_\eta(W_2)+\kappa(\eta)+\pi.
\]
Neither coefficient occurs in the resulting estimate. To carry out the same elimination in arbitrary dimension we introduce recursively the operators and divisors
\[
 \mathcal D_0\varphi=\varphi,\qquad \nu_j=\mathcal D_{j-1}\psi_j,\qquad
 \mathcal D_j\varphi=\left(\frac{\mathcal D_{j-1}\varphi}{\nu_j}\right)',
 \qquad 1\le j\le r.
\]
To compute the divisors, consider the determinant $\mathcal W_j(\varphi)=W(\psi_1,\ldots,\psi_{j-1},\varphi)$. We have the identity
\[
 \mathcal W_j(\varphi)'W_j-\mathcal W_j(\varphi)W_j'
       =W_{j-1}\mathcal W_{j+1}(\varphi).
\]
Indeed, in differentiating a Wronskian only the last row need be differentiated, since differentiation of any other row produces two identical rows. In $\mathcal W_{j+1}(\varphi)$ we use the leading block of determinant $W_{j-1}$ to eliminate the first $j-1$ entries of each of the last two rows. The two rows of the remaining two-by-two block are $(W_j,\mathcal W_j(\varphi))/W_{j-1}$ and $(W_j',\mathcal W_j(\varphi)')/W_{j-1}$. Taking determinants proves the identity, including the case $j=1$ with $W_0=1$.

We claim that at each step
\[
 \frac{\mathcal D_{j-1}\varphi}{\nu_j}=\frac{\mathcal W_j(\varphi)}{W_j},\qquad
 \mathcal D_j\varphi=\frac{W_{j-1}\mathcal W_{j+1}(\varphi)}{W_j^2}.
\]
For $j=1$ the first equality follows from $\nu_1=W_1$. For any $j$ the second follows from the first by differentiation and the determinant identity. If $j<r$, substitution of $\psi_{j+1}$ for $\varphi$ in the second equality yields
\[
 \nu_{j+1}=\frac{W_{j-1}W_{j+1}}{W_j^2}.
\]
Dividing the expression for $\mathcal D_j\varphi$ by this divisor proves the first equality at the next step. This completes the induction and shows in particular that all the divisors are nonvanishing in a neighborhood of $\eta$.

Now write $\varphi=\sum_{i=1}^\ell\alpha_i \psi_i$, where $\alpha_\ell\ne0$. By linearity in the last column, $\mathcal W_\ell(\varphi)=\alpha_\ell W_\ell$, so that $\mathcal D_{\ell-1}\varphi=\alpha_\ell\nu_\ell$. In particular none of the preceding transforms vanishes identically. Suppose for the moment that they have no zeros on $\eta$. Applying \eqref{var:dif} to $\mathcal D_{j-1}\varphi/\nu_j$ for $j<\ell$, we obtain
\[
 V_\eta(\mathcal D_{j-1}\varphi)\le V_\eta(\nu_j)+V_\eta(\mathcal D_j\varphi)+\kappa(\eta)+\pi .
\]
Since $V_\eta(\mathcal D_{\ell-1}\varphi)=V_\eta(\nu_\ell)$, successive application of these inequalities in reverse order yields
\begin{align*}
 V_\eta(\varphi)&\le \sum_{j=1}^\ell V_\eta(\nu_j)+(\ell-1)(\kappa(\eta)+\pi)\\
 &\le 4\sum_{j=1}^r V_\eta(W_j)+(m-1)(\kappa(\eta)+\pi).
\end{align*}
Indeed, each Wronskian occurs in at most three consecutive divisors, with absolute exponents bounded successively by $1,2,1$. This accounts for the factor four.

We now take $\varphi=f^{(q)}$, assuming that $f^{(q)}\not\equiv0$. The coefficients of its expansion may change on passing from one subarc to the next, but the function itself continues along the entire arc. This observation is important for the dependence of our estimate on $N$.

Indeed, the first $q$ differentiations involve no choice of a basis. We may therefore apply \eqref{var:dif} to $f,\ldots,f^{(q-1)}$ on the \emph{whole} arc, still assuming that the intermediate functions have no zeros there. In this way the endpoints contribute only $q\pi$ instead of $qJ_\Gamma\pi$, and the bound remains linear in $N$. Adding the estimates for $f^{(q)}$ on the individual subarcs, we obtain
\begin{equation}\label{var:sub}
\begin{aligned}
 V_\Gamma(f)\le{}&4\sum_\eta\sum_{j=1}^r V_\eta(W_{j,\eta})\\
 &+(m-1)(\kappa(\Gamma)+J_\Gamma\pi)+q(\kappa(\Gamma)+\pi).
\end{aligned}
\end{equation}

It remains to remove the restriction on the intermediate zeros. For this purpose we translate the parametrized arc, together with its points of subdivision, by a small complex number. We continue the original germs along a finite chain of overlapping coordinate disks, keeping separate the germs at the two endpoints in the case of a full circle. All linear relations are preserved under continuation, and for sufficiently small translations the chosen Wronskians remain nonzero on the corresponding pieces.

On slightly smaller compact neighborhoods each of the nontrivial intermediate functions has only finitely many zeros. For any such zero $\zeta$ the translations to be excluded belong to the set of differences $\zeta-h(\tau)$, of planar measure zero. We can thus apply \eqref{var:sub} to a sequence of translates approaching the original arc with the same subdivision and curvature. The only functions left in \eqref{var:sub} are $f$ and the chosen Wronskians. Their logarithmic derivatives converge uniformly on the respective parameter intervals, so passage to the limit involves no question of continuity of the variation of argument at a zero.

If $f^{(q)}\equiv0$, which is always the case for $r=0$, the function $f$ is a polynomial of degree at most $q-1$. We then stop at the last nonzero derivative and use the same translation argument to bound $V_\Gamma(f)$ by $3\pi(q-1)$. In the remaining case we substitute \eqref{var:wr} in \eqref{var:sub} and use $\kappa(\Gamma)\le2\pi$ and $J_\Gamma\le2L(\Gamma)+1$ to obtain
\[
 \frac{V_\Gamma(f)}\pi\le
 8E_s+3(m+q-1)+\left(\frac{10b_*}\pi+2(m-1)\right)L(\Gamma).
\]
The coefficient of $L(\Gamma)$ is $10\sqrt2/\pi+2<36/5$ for $m=2$ and $(5/\pi+2)m-2<18m/5$ for $m\ge4$. This proves the proposition.
\end{proof}

\Needspace{7\baselineskip}\subsubsection{Selecting the boundary of a counting domain}\label{sec:contour}

The area estimate \eqref{var:L2} need not bound the $L$-length of a prescribed circle. We shall therefore leave some freedom in the choice of the boundary of the counting domain. Averaging over circles and radial intervals within this margin, we shall select a contour and apply \eqref{var:arg} to each of its sides.

Consider the annulus $R_1<|h-p|<R_2$, which for the purposes of averaging may contain critical values. In the logarithmic coordinates of Section~\ref{prep:two} we write
\[
 h=p+\sigma\exp(u+\ii\theta),\qquad w=\log(R_2/R_1),\qquad
 S_{p,\sigma}(u,\theta)=\exp(u)S(h),
\]
where $\sigma\in\{1,-1\}$ specifies the reference direction. Under this parametrization lengths are multiplied by $\exp u$ and areas by $\exp(2u)$. Thus the density of $L$ in the logarithmic rectangle is $S_{p,\sigma}$, and the integral of its square over the rectangle corresponding to one turn is at most $\pi K_s^2$.

Denote by $\Gamma_R$ the circle of radius $R$ centered at $p$, and by $\Lambda_\theta$ the open radial interval crossing the annulus at angle $\theta$. Applying the Cauchy--Schwarz inequality on a circle, we obtain
\[
 L(\Gamma_{\exp u})^2
 =\left(\int_0^{2\pi} S_{p,\sigma}(u,\theta)\,\dd\theta\right)^2
 \le 2\pi\int_0^{2\pi} S_{p,\sigma}(u,\theta)^2\,\dd\theta .
\]
The analogous inequality on a radial interval has the factor $w$ in place of $2\pi$. Averaging in each case over the remaining variable, we obtain for any interval $I$ of angles of length $0<\alpha\le2\pi$
\[
 \frac1w\int_{\log R_1}^{\log R_2} L(\Gamma_{\exp u})^2\,\dd u
      \le\frac{2\pi^2 K_s^2}{w},\qquad
 \frac1\alpha\int_I L(\Lambda_\theta)^2\,\dd\theta
      \le\frac{\pi w K_s^2}{\alpha}.
\]
For any threshold strictly greater than the corresponding root mean square bound, the length falls below the threshold on a set of parameters of positive measure. We may thus exclude circles and rays passing through critical values or zeros of the $F_j$. We can even require that the contour miss all zeros of a prescribed finite collection of nontrivial period germs and of all their continuations. Indeed, since the covering has countably many sheets and the zeros are isolated, the exceptional parameters form at most a countable set.

In the case of a disk we shall vary the radius in a band of logarithmic width $1/2$. At each end of an annulus we take a band of width $\delta=1.38$, slightly less than the value $\log4$ required in the covering argument. We reserve an angular margin of $\vartheta=0.01$. For each positive value of $a=\min(m,c)$ we abbreviate
\[
 b_2(a)=C_s+41nm(m+s)a .
\]
For each choice of width and angular range indicated below, one can find a circle or a radial interval on which all the prescribed branches satisfy the corresponding inequality
\begin{equation}\label{var:three}
\begin{array}{lll}
 V_{\Gamma_R}(f)/\pi < b_0 &\quad& w=1/2,\\
 V_{\Gamma_R}(f)/\pi < b_1 && w=\delta,\\
 V_{\Lambda_\theta}(f)/\pi < b_2(a) && w\le 50a^2,\quad \alpha\ge\pi-\vartheta .
\end{array}
\end{equation}
Indeed, inserting the root mean square bounds $\pi K_s\sqrt{2/w}$ and $K_s\sqrt{\pi w/\alpha}$ in \eqref{var:arg} and using \eqref{var:L2}, we need only verify the numerical inequalities
\[
 \frac{144}{25}\,2\pi<37,\qquad
 \frac{144}{25}\pi\sqrt{\frac2\delta}<22,\qquad
 \frac{144}{25}\sqrt{\frac{50\pi}{\pi-\vartheta}}<41 .
\]
Since all three inequalities are strict, we can choose length thresholds slightly above the root mean square bounds and still retain a positive margin in each estimate. The same margin applies to every compact subarc. Taking the supremum over the compact subintervals therefore preserves the strict inequality on the open radial interval.

\Needspace{5\baselineskip}\paragraph*{\textit{Counting in a disk.}}
Consider a single-valued holomorphic function $f\not\equiv0$ in $|h-p|<R$, belonging locally to $\V$ at every ordinary point of the disk. We allow other branches to have singularities in this disk. By the first estimate in \eqref{var:three} we can choose a circle of radius $R\exp(-1/2)<R'<R$ on which, by uniqueness of continuation, the branch in \eqref{var:arg} coincides with $f$. The argument principle bounds the number of zeros inside this circle, and hence in the smaller closed disk, by a quantity strictly less than $b_0/2$. Since $b_0$ and the number of zeros are integers, we conclude that
\begin{equation}\label{var:disk}
 \mathcal N_{\{|h-p|\le R\exp(-1/2)\}}(f)\le P_s=\frac{b_0-1}{2}.
\end{equation}

\Needspace{11\baselineskip}\subsection{Step II. Counting zeros in an annulus of arbitrary width}\label{step:two}

In \eqref{var:disk} we had a single branch of the period on the whole disk. In $\mathcal A$, continuation around the center may change the branch. We therefore count zeros in a rectangle in the covering strip $\mathcal S$ of Section~\ref{prep:two}. To perturb the Hamiltonian later we must know in advance what neighborhood of the given real segment the rectangle covers.

\Needspace{6\baselineskip}\begin{proposition}\label{ann:prop}
Suppose that $w>2\delta$. For either sign $\sigma$, let $f$ be a nontrivial branch of a period pulled back by $h=p+\sigma e^z$ to $\mathcal S$, real for real $z$. Then some open rectangle $\mathcal R\subset\mathcal S$ on which the covering map is injective contains the closed rectangle
\[
 \log R_1+\delta\le\Re z\le\log R_2-\delta,\qquad |\Im z|\le\vartheta ,
\]
and satisfies the estimate
\begin{equation}\label{eq:rank}
 \mathcal N_{\mathcal R}(f)\le(a+2)(b_1+1).
\end{equation}
\end{proposition}

The vertical sides project to circles or circular arcs. The difficulty lies with the horizontal sides, whose projections must traverse almost the entire annulus. A bound on the area alone cannot ensure a short crossing. Indeed, in a logarithmic rectangle of width $w$ and height $2\pi$ the constant density $1/\sqrt w$ assigns area $2\pi$ to the rectangle and length at least $\sqrt w$ to every curve joining its vertical sides. We therefore choose the horizontal sides by the area estimate only when $\sqrt w$ is bounded by a constant multiple of $a$. For wider annuli we use the short middle circle of \eqref{ann:length} to compare the two sides directly.

\Needspace{6\baselineskip}\subsubsection{Sectors of bounded width}\label{sec:rank}

Suppose first that $2\delta<w<50a^2$, so that $a\ge1$. In the coordinates $z=u+\ii\theta$ we choose the abscissas of the vertical sides in the intervals
\begin{equation}\label{ann:ends}
 u_-\in(\log R_1,\log R_1+\delta),\qquad
 u_+\in(\log R_2-\delta,\log R_2)
\end{equation}
using the estimate for circles with constant $b_1$ in \eqref{var:three}. The intervals $(-\pi,-\vartheta)$ and $(\vartheta,\pi)$ both have length $\pi-\vartheta$. We can thus choose $\theta_-$ in the former and $\theta_+$ in the latter by the radial estimate in \eqref{var:three}. We apply it to rays crossing the whole annulus and only then restrict them to $u_-<u<u_+$. All four sides can be chosen free of zeros.

The covering map takes the resulting rectangle $\mathcal R$ one-to-one onto a sector of angle less than $2\pi$. The sum of the total variations of the argument is less than $2\pi b_1$ on the two circular arcs and less than $2\pi b_2(a)$ on the two radial segments. By the argument principle,
\begin{equation}\label{var:sector}
 \mathcal N_{\mathcal R}(f)< b_1+b_2(a).
\end{equation}
To verify \eqref{eq:rank}, it remains to check that the difference $(a+2)(b_1+1)-b_1-b_2(a)$ is positive. It equals
\[
 a\big[C_s-19nm(m+s)\big]+22nm(m+s)+a+2 .
\]
For $n\ge3$ the expression in brackets is itself positive. Its constant term in $s$ equals $57$ for $n=3$, and for $n\ge4$ its positivity follows already from $6n^2-2-19n>0$. The coefficient of $s$ is $(8n-19)nm+3>0$. For $n=2$ the expression in brackets reduces to $-23-9s$. In this case $a\le2$, so the whole difference is at least $134+70s$. This proves the proposition for annuli in the first range.

\Needspace{6\baselineskip}\subsubsection{A polynomial relation for the monodromy of a wide annulus}

Suppose now that $w\ge50a^2$. The role of the monodromy is particularly clear when one circuit multiplies the period by $e^{2\ii\alpha}$, with $\alpha$ real. Cut the annulus along the ray opposite to that on which the period is real. By reflection the values on the two banks are complex conjugates. Moreover, the upper value is $e^{2\ii\alpha}$ times the lower one. The entire image of the upper bank thus lies on the line $e^{\ii\alpha}\R$, however long the cut. For an arbitrary branch we shall need an annihilating polynomial with all its roots on the unit circle. Unipotence of the individual local monodromies alone implies no such restriction on the spectrum of their product.

\Needspace{5\baselineskip}\begin{lemma}\label{ann:mon}
If $w\ge50a^2$, then every eigenvalue of $M_0$ is a root of unity. A single monic polynomial $\chi$ of degree $k=a+1$ with zeros at roots of unity annihilates both $M_{\rm aff}$ and the induced monodromy on $\V$.
\end{lemma}

\begin{proof}
Transport a nonzero class $v$ in the homology of the compact fiber, with complex coefficients, once around $\Gamma_*$. The initial and final Hodge norms are measured in the same fiber. Integrating \eqref{met:metric} for $j=1$ and using \eqref{ann:length}, we obtain
\begin{equation}\label{ann:transport}
 \left|\log\frac{\norm{M_0v}_{h_*}}{\norm{v}_{h_*}}\right|
 \le\frac12\int_{\Gamma_*}\rho(h)|\dd h|
 \le\frac{\pi^2}{w}.
\end{equation}
Taking an eigenvector, we find that $|\log|\lambda||\le\pi^2/w$ for every eigenvalue $\lambda$ of $M_0$. To see why this forces the eigenvalues to be roots of unity, consider the lattice $\Lambda$ of Lemma~\ref{ann:variation}. On this lattice $M_0$ has a matrix $B\in\operatorname{GL}_{\nu}(\Z)$, where $\nu=\operatorname{rank}\Lambda\le a$. If $\nu=0$, all eigenvalues of $M_0$ equal $1$. If $\nu=1$, the lattice action is multiplication by $\pm1$.

\emph{Comparing traces.}
Assume that $\nu\ge2$. We shall prove that $B$ and $B^\ell$ have the same characteristic polynomial for a suitable prime $\ell$. It suffices to compare the traces of their first $\nu$ powers. We need $\ell$ large enough for a congruence of traces to force equality, yet small enough for the largest exponent $\ell\nu$ to remain of order $\nu^2$. This accounts for the quadratic lower bound on $w$.

By Bertrand's postulate there exists a prime $4\nu<\ell<8\nu$. Write $\tau_j=\operatorname{tr}(B^j)$. Reducing modulo $\ell$, we can triangularize $B^j$ over an algebraic closure of $\mathbb F_\ell$. If $\beta_i$ are the diagonal entries, the Frobenius identity implies
\[
 \tau_{\ell j}=\sum_i\beta_i^\ell
 =\Big(\sum_i\beta_i\Big)^\ell=\tau_j
 \quad\text{in }\mathbb F_\ell ,
\]
since the sum belongs to the prime field. Over $\mathbb{C}$ the trace of a power is the corresponding power sum of the eigenvalues counted with multiplicity, irrespective of the sizes of the Jordan blocks. For $1\le j\le\nu$ and $\lambda_*=\ell/\nu$, it follows from \eqref{ann:transport} and $w\ge50\nu^2$ that
\[
 \begin{aligned}
 |\tau_{\ell j}-\tau_j|
 &\le \nu\left(\exp\frac{\pi^2\ell j}{50\nu^2}
                   +\exp\frac{\pi^2j}{50\nu^2}\right)\\
 &<\nu\left(\exp(\lambda_*/5)+\exp(1/10)\right)<\ell .
 \end{aligned}
\]
Here we used $\pi^2<10$ and $\nu\ge2$. For the last inequality, observe that the convex function $\exp(\zeta/5)+\exp(1/10)-\zeta$ is negative at both ends of $[4,8]$. The difference of the traces is divisible by $\ell$ and has absolute value less than $\ell$. Hence $\tau_{\ell j}=\tau_j$ in $\Z$.

To recover the characteristic polynomial, expand $\det(I-zB)=\sum_{i=0}^\nu d_i z^i$. Its logarithmic derivative near the origin is $-\sum_{j\ge1}\tau_j z^{j-1}$. Multiplication by the determinant and comparison of coefficients yield Newton's identities
\[
 d_0=1,\qquad i d_i=-\sum_{j=1}^i d_{i-j}\tau_j,\qquad 1\le i\le\nu .
\]
For $B^\ell$ the recursion is identical, so the two characteristic polynomials coincide. Consequently the map raising a number to the $\ell$th power permutes the finite set of distinct eigenvalues of $B$. Each eigenvalue therefore satisfies $\lambda^{\ell^v}=\lambda$ for some $v\ge1$. Invertibility of $B$ excludes zero, so every such $\lambda$ is a root of unity. The assertion for $M_0$ now follows from Lemma~\ref{ann:variation}.

\emph{Returning to affine homology.}
By \eqref{met:ses}, in a basis extending a basis of $\ker\iota_*$ the matrix of $M_{\rm aff}$ is block triangular with diagonal blocks $I_{d-1}$ and $M_0$. Write $\chi_0$ for the characteristic polynomial of $M_0$. By the Cayley--Hamilton theorem the image of $\chi_0(M_{\rm aff})$ lies in $\ker\iota_*$. A single factor $M_{\rm aff}-I$ annihilates the whole kernel.

When $c<m$ we obtain a polynomial of smaller degree by applying $M_{\rm aff}-I$ first. Its image $W$ has dimension $\nu_{\rm aff}\le c$ by Lemma~\ref{ann:variation}. The block form above shows that all zeros of the characteristic polynomial $\chi_W$ of the restriction to $W$ are roots of unity. We take $\chi_W=1$ if $W=0$. Thus in the two cases we may choose
\[
 \chi(\zeta)=
 \begin{cases}
 (\zeta-1)\chi_0(\zeta),&m\le c,\\
 (\zeta-1)^{c-\nu_{\rm aff}+1}\chi_W(\zeta),&c<m .
 \end{cases}
\]
In the second case the extra $c-\nu_{\rm aff}$ factors bring the degree up to $a+1$. In particular, $\chi(\zeta)=\zeta-1$ if $c=0$. Finally, continuation $M$ of period germs satisfies $MI_\gamma=I_{M_{\rm aff}\gamma}$, whence $\chi(M)I_\gamma=I_{\chi(M_{\rm aff})\gamma}=0$. These germs span $\V$.
\end{proof}

The order of the argument is important. We used the integral lattice on homology before passing to the period germs, among which there may be complex linear relations. Even on homology the monodromy need not have finite order. For example, a nontrivial twist at a node satisfies $(T_\xi-I)^2=0$ since the vanishing cycle has zero self-intersection, but its powers are all distinct. Thus one cannot in general discard repeated factors of $\chi$.

\Needspace{6\baselineskip}\subsubsection{Petrov's argument on the two banks}\label{sec:banks}

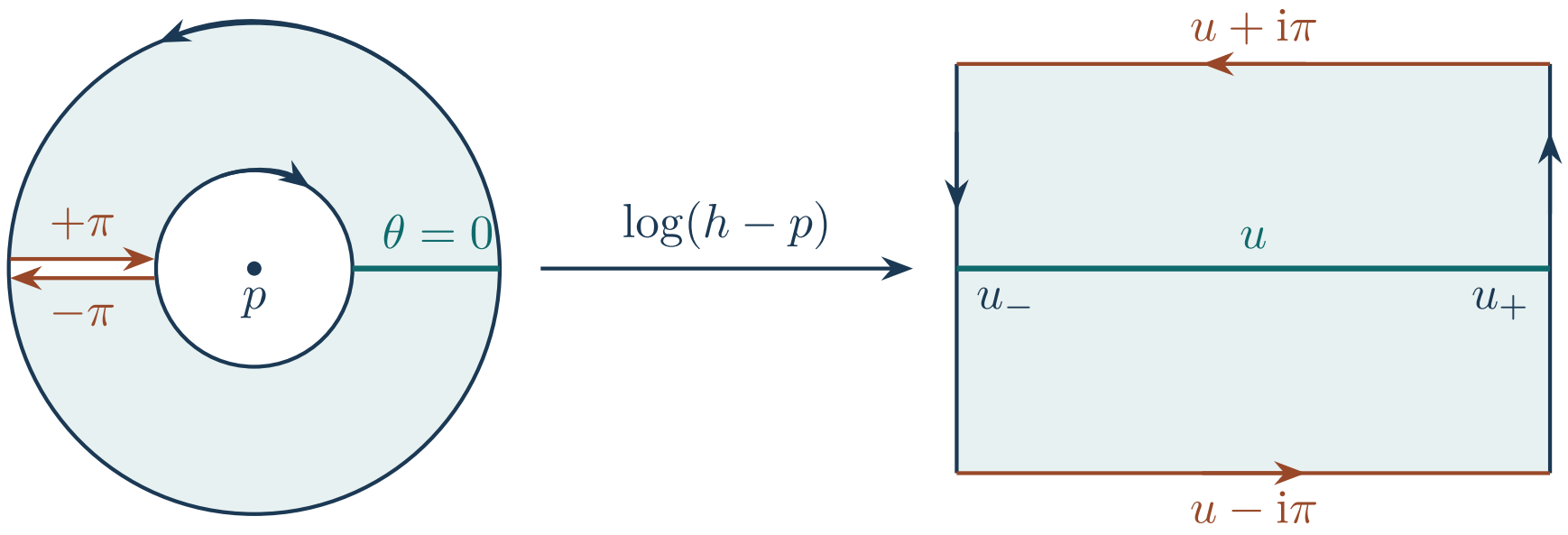
\begin{figure}[htbp]
\centering
\begin{tikzpicture}[>=Stealth,thick,font=\small]
\begin{scope}[shift={(-3.95,0)}]
\draw[even odd rule,ink,fill=soft] (0,0) circle (1.8) (0,0) circle (.72);
\fill[ink] (0,0) circle (1.5pt) node[below] {$p$};
\draw[ocean,very thick] (.72,0)--(1.8,0) node[pos=.58,above] {$\theta=0$};
\draw[white,line width=4.5pt] (-.735,0)--(-1.78,0);
\draw[rust,->] (-1.79,.07)--(-.73,.07) node[pos=.5,above] {$+\pi$};
\draw[rust,->] (-.73,-.07)--(-1.79,-.07) node[pos=.5,below] {$-\pi$};
\draw[ink,->] (52:1.8) arc (52:113:1.8);
\draw[ink,->] (110:.72) arc (110:55:.72);
\end{scope}
\draw[ink,->] (-1.85,0)--(.88,0) node[pos=.5,above] {$\log(h-p)$};
\fill[soft] (1.2,-1.5) rectangle (5.55,1.5);
\draw[ink] (1.2,-1.5)--(1.2,1.5) (5.55,-1.5)--(5.55,1.5);
\draw[ink,->] (1.2,1)--(1.2,.42);
\draw[ink,->] (5.55,.4)--(5.55,1);
\draw[rust] (1.2,1.5)--(5.55,1.5) (1.2,-1.5)--(5.55,-1.5);
\draw[rust,->] (3.76,1.5)--(3,1.5) node[pos=.5,above] {$u+\ii\pi$};
\draw[rust,->] (3,-1.5)--(3.76,-1.5) node[pos=.5,below] {$u-\ii\pi$};
\draw[ocean,very thick] (1.2,0)--(5.55,0) node[pos=.5,above] {$u$};
\node[ink,below right] at (1.2,0) {$u_-$};
\node[ink,below left] at (5.55,0) {$u_+$};
\end{tikzpicture}
\caption{The case $\sigma=1$. The two banks of the cut on the left correspond to the horizontal edges of the rectangle. The branch is real on the middle segment. Arrows indicate the positive boundary orientation of the counting domain.}
\label{fig:strip}
\end{figure}

We return to the cut of $\mathcal A$ along the ray opposite to that on which $f$ is real. The points $u+\ii\pi$ and $u-\ii\pi$ on its two banks project to the same point $p-\sigma e^u$ (Figure~\ref{fig:strip}). Following Petrov \cite{Pet90}, we estimate the increment of the argument along a bank by counting the intersections of its image with a line through the origin. The point is to choose the line so that the function whose zeros record these intersections satisfies a monodromy relation of degree one less.

On holomorphic functions in $\mathcal S$ the half-turn is the translation
\[
 (\mathcal T\varphi)(z)=\varphi(z+\ii\pi).
\]
Denote by $\V_\sigma$ the space of periods pulled back under $p+\sigma e^z$. Each of the two operators $\mathcal T^{\pm1}$ takes $\V_\sigma$ into $\V_{-\sigma}$, while $\mathcal T^2$ acts on $\V_\sigma$ as the monodromy. A change of base point merely conjugates this action. We may therefore write, by Lemma~\ref{ann:mon},
\[
 \chi(\mathcal T^2)f=0,\qquad
 \chi(\zeta)=\prod_{j=1}^k(\zeta-e^{2\ii\alpha_j}),\qquad \alpha_j\in\R .
\]
On the upper bank take the line $e^{\ii\alpha_1}\R$ corresponding to the first factor. The intersections are characterized by $\Im(e^{-\ii\alpha_1}f(u+\ii\pi))=0$. To iterate the argument we must extend this imaginary part holomorphically from the real axis. Reflection supplies the required conjugate value on the other bank. Accordingly, starting with $\phi_0=f$, we define successively
\begin{equation}\label{ann:half}
 \phi_j=\frac{e^{-\ii\alpha_j}\mathcal T-e^{\ii\alpha_j}\mathcal T^{-1}}{2\ii}\,\phi_{j-1}
 =\frac{e^{-\ii\alpha_j}}{2\ii}\mathcal T^{-1}
       (\mathcal T^2-e^{2\ii\alpha_j})\phi_{j-1},
 \qquad 1\le j\le k .
\end{equation}
Compare \eqref{ann:half} with the iteration of the Petrov operator in Binyamini and Yakovenko \cite[Lemma~4.5, formulas~(4.11)--(4.12)]{BY09}. Their operator involves a full turn. Since $\mathcal T$ is a half-turn, the phase $e^{\ii\alpha_j}$ in our formula is a square root of the corresponding zero of $\chi$. In the annular estimate of \cite[Lemmas~43--44]{BNY10} the number of iterations is controlled by the order of a differential equation. Here it is bounded by $a+1$, the degree of the polynomial in Lemma~\ref{ann:mon}.

The second expression in \eqref{ann:half} exhibits the factor removed from the annihilating polynomial at each step. Since Laurent polynomials in $\mathcal T$ commute on the space of holomorphic functions in $\mathcal S$, we have
\[
 \phi_j\in\V_{(-1)^j\sigma},\qquad
 \prod_{\ell=j+1}^k(\mathcal T^2-e^{2\ii\alpha_\ell})\phi_j=0 .
\]
In particular, $\phi_k\equiv0$. The first expression in \eqref{ann:half} shows that the symmetry $\phi_j(\bar z)=\overline{\phi_j(z)}$ persists at every step. It holds initially by reflection. If it holds at step $j-1$, the two terms in the numerator are conjugate for real $u$. Hence $\phi_j$ is real there, and the symmetry follows throughout the strip by the identity theorem. The intersections on both banks are thus described by a single real function,
\begin{equation}\label{ann:banks}
 \begin{aligned}
 \phi_j(u)&=\Im\bigl(e^{-\ii\alpha_j}\phi_{j-1}(u+\ii\pi)\bigr)\\
       &=-\Im\bigl(e^{\ii\alpha_j}\phi_{j-1}(u-\ii\pi)\bigr).
 \end{aligned}
\end{equation}

\Needspace{5\baselineskip}\paragraph*{\textit{A common rectangle.}}
Write $j_*$ for the first index for which $\phi_{j_*}\equiv0$. We used the middle circle to estimate the eigenvalues of the monodromy. To count zeros we now need two circles near the ends of the annulus which will serve simultaneously for $\phi_0,\ldots,\phi_{j_*-1}$. This is possible because the length estimate underlying \eqref{var:three} is independent of the branch and the set of admissible radii has positive measure. In choosing $u_-,u_+$ as in \eqref{ann:ends} we need only exclude the countably many real parts of zeros of these functions. For the rectangle
\[
 \mathcal R=\{z:u_-<\Re z<u_+,\ |\Im z|<\pi\}
\]
each vertical side projects onto a full circle, and replacing $\sigma$ by $-\sigma$ merely changes the starting point on that circle. For every one of our functions the total variation of the argument on each vertical side is therefore strictly less than $\pi b_1$.

For $1\le j<j_*$ consider the distinct real zeros of $\phi_j$ in $(u_-,u_+)$. If there are $\ell_j$ such zeros, their abscissas divide each horizontal side into $\ell_j+1$ intervals. On an interval where $\phi_j>0$, the rotations in \eqref{ann:banks} take the values of $\phi_{j-1}$ on the upper bank into the upper half-plane and those on the lower bank into the lower half-plane. If $\phi_j<0$, the half-planes are interchanged. However often the argument changes direction, its \emph{net} change on any such interval has absolute value at most $\pi$.

Every zero of $\phi_{j-1}$ on either bank occurs at a subdivision point. Local factorization at a zero ensures the existence of the two one-sided limiting directions. Thus the principal value of the change of argument on each horizontal side has absolute value at most $\pi(\ell_j+1)$.

Omitting the nonnegative boundary term in \eqref{ann:principal}, we obtain
\[
 \mathcal N_{\mathcal R}(\phi_{j-1})
 <b_1+\ell_j+1\le b_1+\mathcal N_{\mathcal R}(\phi_j)+1 .
\]
Since the counts and $b_1$ are integers, the strict inequality implies $\mathcal N_{\mathcal R}(\phi_{j-1})\le b_1+\mathcal N_{\mathcal R}(\phi_j)$.

At the last step $\phi_{j_*}\equiv0$. After rotation the values on both banks are real, so the argument is constant between successive zeros. Both horizontal principal values now vanish, and $\mathcal N_{\mathcal R}(\phi_{j_*-1})<b_1$. Applying the preceding inequality successively in reverse order, always in the same rectangle, we find
\begin{equation}\label{ann:wide}
 \mathcal N_{\mathcal R}(f)\le j_* b_1-1\le(a+1)b_1-1 .
\end{equation}
The exponential projection is one-to-one on the open rectangle and preserves multiplicities. This estimate and \eqref{var:sector} prove Proposition~\ref{ann:prop}. The contour may depend on the branch, but the closed rectangle in the proposition is common to all branches. In particular we can fix small complex disks about prescribed points of its real interval before perturbing the Hamiltonian.

\Needspace{5\baselineskip}\begin{example}\label{ex:halfturn}
Even in dimension two the change of ray in \eqref{ann:half} cannot be ignored. Consider $\varphi(z)=(1+e^z)e^{z/2}$ and $f(z)=z\varphi(z)$. A full turn takes $\varphi$ to $-\varphi$ and $f$ to $-f-2\pi\ii\varphi$. The double root $-1$ corresponds to the angles $\alpha_1=\alpha_2=\pi/2$, so both difference operators reduce to $-(\mathcal T+\mathcal T^{-1})/2$. Substituting $\varphi(z\pm\ii\pi)=\pm\ii(1-e^z)e^{z/2}$, we obtain
\[
 \phi_1(z)=\pi(1-e^z)e^{z/2},\qquad \phi_2(z)=0 .
\]
Since $\phi_1/\varphi$ is not affine in $z$, the first iterate $\phi_1$ lies outside the original span of $\varphi,f$.
\end{example}

\Needspace{13\baselineskip}\subsection{Step III. From local counts to arbitrary Hamiltonians}\label{step:three}\leavevmode\par

\Needspace{5\baselineskip}\subsubsection{Following finitely many ovals}\label{sec:global}

An arbitrarily small perturbation may remove a multiple zero from the real axis. For instance, replacing $(h-t)^2$ by $(h-t)^2+\epsilon$ with $\epsilon>0$ splits the double zero into a pair of nonreal zeros. Both lie in any prescribed complex neighborhood of $t$ for sufficiently small $\epsilon$. This is why in \eqref{var:disk} and \eqref{eq:rank} we counted zeros in complex neighborhoods of the real segments in question. We shall choose these neighborhoods before fixing the size of the perturbation.

Fix a real polynomial $H=H_{\lambda_0}$ of degree at most $d$ and a form $\omega$, which we keep fixed as we vary the Hamiltonian. In view of \eqref{eq:count} we need a bound for
\[
 \sum_{(t,\gamma)\in\mathcal F}\mathfrak z(t,\gamma)
\]
uniform over all nonempty finite collections $\mathcal F$ of distinct pairs with positive contribution. For the ovals at any one height we apply Lemma~\ref{lem:ovalgraph} in mutually disjoint real tubes. About each distinct height $t$ choose a closed disk of radius $R(t)$ on which all the corresponding graph periods are defined. We take the disks about different heights disjoint.

By Lemma~\ref{lem:ultradense} we can approximate the given Hamiltonian by real ultra-Morse polynomials $H_\nu=H_{\lambda_\nu}$ of degree $d$ with $\lambda_\nu\to\lambda_0$. Write $I_{\gamma,\nu}=I_{\gamma,\lambda_\nu}$. For any sufficiently small fixed radii $0<\epsilon(t)<e^{-1/2}R(t)$, Rouch\'e's theorem implies
\begin{equation}\label{eq:preserve}
 \mathcal N_{\{|h-t|<\epsilon(t)\}}(I_{\gamma,\nu})
 =\mathfrak z(t,\gamma)
 \qquad ((t,\gamma)\in\mathcal F)
\end{equation}
for all sufficiently large $\nu$. Indeed, the smaller disks isolate the original zeros. On their boundary circles the original periods are bounded away from zero and the perturbed periods converge uniformly by joint holomorphy. In particular, none of the perturbed germs entering the count vanishes identically. We may still decrease the radii, provided we do so before fixing $\nu$.

\Needspace{5\baselineskip}\paragraph*{\textit{Limits of the critical values.}}
Label the $D$ critical values of each $H_\nu$. Passing to a subsequence in the compact space $(\PP^1)^D$, we may assume that all the labeled values converge. We use the notation
\[
 \xi_{\nu,j}\longrightarrow\xi_j,\qquad
 \Sigma_\nu=\{\xi_{\nu,1},\ldots,\xi_{\nu,D}\},\qquad
 \Sigma_{\rm lim}=\{\xi_j:\xi_j\ne\infty\}.
\]
There are only finitely many permutations of the labels. On a further subsequence complex conjugation therefore induces the same permutation for every $\nu$. In particular, nonreal finite limits occur in conjugate pairs with equal multiplicities.

Every compact subset of $\mathbb{C}\setminus\Sigma_{\rm lim}$ is disjoint from $\Sigma_\nu$ for all sufficiently large $\nu$. For the choice of contours this is all we need to know about $\Sigma_{\rm lim}$. In counting the critical values they enclose we shall use the full list of limits, with repetitions. Neither argument requires that $\Sigma_{\rm lim}$ coincide with the set of critical values of $H$.

\Needspace{5\baselineskip}\paragraph*{\textit{One count per family.}}
Consider a real segment with a simply connected neighborhood consisting of ordinary values of $H_\nu$ and containing the small disks assigned to this segment. By Lemma~\ref{lem:ovalfamilies} at most $g+1$ families of ovals occur over the segment. For each selected height the period of the corresponding family agrees, up to orientation, with the graph period on a short real interval, hence on the whole small disk by analytic continuation. Disks about different heights are disjoint. At the same height distinct selected ovals remain in disjoint tubes and so belong to different families. We may thus count zeros just once for each family, even if two different families have identical periods.

\Needspace{5\baselineskip}\subsubsection{A covering adapted to the limiting critical values}\label{sec:cover}

Near a cluster of critical values, disks of ordinary values may have to be taken on arbitrarily many different scales. We shall use disks where the ratio of scales is bounded or where a particular period extends through the cluster. A single annular estimate will then suffice for all intermediate scales.

Mark the real points of $\Sigma_{\rm lim}$. For each nonreal conjugate pair mark the point in the upper half-plane and its projection onto the real axis. The former determines the distance of both points from any real center. The latter will allow us to choose the radii of the disks. Denote the set of distinct marks by $E$, taking $E=\{0\}$ if $\Sigma_{\rm lim}$ is empty. With this convention we have
\[
 E_{\R}=E\cap\R,\qquad k_{\R}=|E_{\R}|,\qquad k_E=|E|,
 \qquad 1\le k_{\R}\le k_E\le D .
\]
For each selected height $t\in E_{\R}$ we use the disk of radius $R(t)$ already chosen about it. This disk may meet $\Sigma_\nu$. Nevertheless, by Lemma~\ref{lem:ovalgraph} the graph periods are holomorphic there and have the local period property required in \eqref{var:disk}. To bound their number, continue the disjoint graphs to a common nearby real ordinary value of $H_\nu$. By Lemma~\ref{lem:ovalfamilies} there are at most $g+1$ of them.

To every other selected height assign a nearest real mark $p$, resolving a tie once for all the ovals at that height. On either side of this mark write $h=p+\sigma \tau$, where $\sigma=\pm1$ and $0<\tau\le \tau_{\max}$. Here $2\tau_{\max}$ is the distance to the next real mark in the chosen direction, with $\tau_{\max}=\infty$ if there is no such mark. For each $\xi\in\Sigma_{\rm lim}$ its projection $\Re\xi$ is marked, and throughout this interval $p$ is a nearest real mark. Hence
\begin{equation}\label{eq:nearest}
 \operatorname{dist}(p+\sigma \tau,\Sigma_{\rm lim})\ge \tau,
\end{equation}
where the distance to the empty set is infinite.

On the $\tau$-axis we distinguish the distances $|\zeta-p|\in(0,\tau_{\max})$ for $\zeta\in E$, counting each distance only once. We call them \emph{breakpoints}. If an interval $(l,u)\subset(0,\tau_{\max})$ contains no breakpoint, then
\begin{equation}\label{eq:empty}
 \{l<|h-p|<u\}\cap\Sigma_{\rm lim}=\varnothing ,
\end{equation}
since the distance to every finite limit in this range occurs among the breakpoints.

\Needspace{5\baselineskip}\paragraph*{\textit{Why the ratio four suffices.}}
Consider first a segment $[v_1,v_2]$ in this coordinate with $v_2/v_1\le4$. A single application of \eqref{var:disk} suffices for this segment. Indeed, if $\tau_0=(v_1+v_2)/2$, then by \eqref{eq:nearest} the closed disk of radius $0.995\tau_0$ about $p+\sigma \tau_0$ misses $\Sigma_{\rm lim}$. The half-length of the segment satisfies
\[
 \frac{v_2-v_1}2=\tau_0\frac{v_2/v_1-1}{v_2/v_1+1}
 \le 3\tau_0/5<0.995e^{-1/2}\tau_0 .
\]
Thus even the smaller disk contains a complex neighborhood of the segment. Only the distance from the midpoint enters the argument, so the segment may contain several breakpoints.

Suppose next that $0<l<u<\infty$, that $(l,u)\subset(0,\tau_{\max})$ contains no breakpoint and that $u/l>4$. Two disks as above cover the end segments $[l,4l]$ and $[u/4,u]$. These segments already cover the interval unless $u/l>16$, in which case we must also count zeros over the middle segment $[4l,u/4]$. For $\beta=0.002$ the annulus
\[
 R_1=l e^\beta<|h-p|<u e^{-\beta}=R_2
\]
has closure disjoint from $\Sigma_{\rm lim}$ by \eqref{eq:empty}, and its width satisfies $w>\log16-2\beta>2\delta$. Here we use the ratio four a second time. In logarithmic coordinates each end disk covers a length $\log4$, more than the margin $\beta$ and the loss $\delta$ in Step~II combined. Thus $\beta_*=\log4-\beta-\delta>0$, and the rectangle
\begin{equation}\label{eq:margin}
 \log(4l)-\beta_*/2<\Re z<\log(u/4)+\beta_*/2,
 \qquad |\Im z|<\vartheta/2
\end{equation}
lies in the common rectangle of Proposition~\ref{ann:prop}, whatever boundary we choose for an individual branch. Its image under $h=p+\sigma e^z$ contains a neighborhood of the middle segment. For large $\nu$ each oriented oval continues along the whole interval $R_1<\tau<R_2$ and its period is real there, as required in Proposition~\ref{ann:prop}. The exponential map is injective on the counting rectangle with nowhere vanishing derivative. Thus the count in the strip includes every zero in the image of \eqref{eq:margin} with its full multiplicity.

\Needspace{5\baselineskip}\paragraph*{\textit{Grouping the breakpoints.}}
Treating successive gaps separately would entail a quadratic bound of $2k_{\R}k_E$ intervals. To obtain a linear bound we use the fact that a disk may cover several breakpoints. On each side having breakpoints, start at the smallest one, say $\tau$, and cover $[\tau,\min(4\tau,\tau_{\max})]$ by a single disk. Repeat at the smallest breakpoint still uncovered until all are covered. We call the starting radii \emph{selected} and for each choose a mark $\zeta$ such that $|\zeta-p|=\tau$.

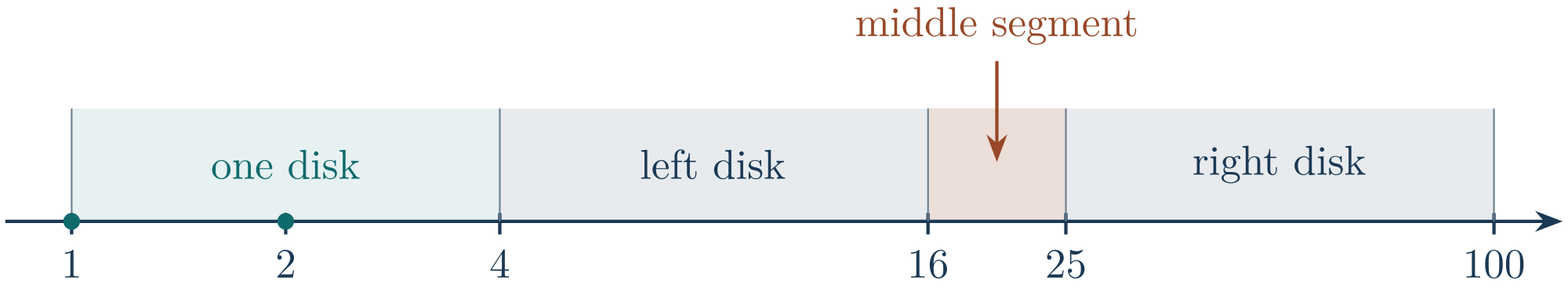
\begin{figure}[htbp]
\centering
\begin{tikzpicture}[>=Stealth,thick,font=\small]
\fill[soft] (0,0) rectangle (3.612,.95);
\fill[ink!10] (3.612,0) rectangle (7.225,.95) (8.388,0) rectangle (12,.95);
\fill[rust!18] (7.225,0) rectangle (8.388,.95);
\draw[ink,->] (-.56,0)--(12.58,0);
\foreach \x/\r in {0/1,1.806/2,3.612/4,7.225/16,8.388/25,12/100}
{\draw[ink] (\x,.07)--(\x,-.11) node[below] {$\r$};}
\foreach \x in {0,3.612,7.225,8.388,12}
{\draw[ink!65,thin] (\x,0)--(\x,.95);}
\foreach \x in {0,1.806}{\fill[ocean] (\x,0) circle (2pt);}
\node[ocean] at (1.806,.48) {one disk};
\node[ink] at (5.41,.48) {left disk};
\node[ink] at (10.19,.48) {right disk};
\draw[rust,<-] (7.806,.5)--(7.806,1.35) node[above] {middle segment};
\end{tikzpicture}
\caption{The horizontal coordinate is $\log \tau$, with ticks labeled by $\tau$. Selecting $1$ also covers the breakpoint $2$. On the remaining interval $[4,100]$ the two end disks leave the middle segment $[16,25]$ for the annular estimate.}
\label{fig:marks}
\end{figure}

For example, take the list of limits $0,0,\pm\ii,\pm2\ii,200,201,202$. To the right of $p=0$ we have $\tau_{\max}=100$ and just two breakpoints, $1$ and $2$. Although the circle of radius $2$ passes through two limits, the real point $2$ lies well inside the disk covering $[1,4]$ (Figure~\ref{fig:marks}).

\Needspace{5\baselineskip}\begin{lemma}\label{lem:greedy}
The total number of radii selected at all centers in both directions is at most $3(k_E-1)$.
\end{lemma}
\begin{proof}
We first count in the positive direction. Denote by $x_\zeta=\Re\zeta$ and $y_\zeta=\Im\zeta$ the coordinates of the mark chosen at a selected radius $\tau$. The projection $x_\zeta$ is itself a mark. If $x_\zeta>p$, we would have $x_\zeta-p\ge2\tau_{\max}$, contrary to $\tau<\tau_{\max}$. Thus $x_\zeta\le p$. To count this selection we decompose its contribution as
\[
 1=\frac{p-x_\zeta}{\tau}+\left(1-\frac{p-x_\zeta}{\tau}\right).
\]
The first summand can be distributed over the intervals between consecutive real marks. The second is small whenever the radius $\tau$ is large compared with the height $y_\zeta$ of the mark.

For the first summand, assign $b/\tau$ to each interval of length $b$ between consecutive real marks in $[x_\zeta,p]$. Fix one such interval $[\xi_*,\xi_*+b]$ and a center $p$ contributing to it. Then $v=p-\xi_*\ge b$. The radii $\tau_1<\cdots<\tau_k$ at $p$ contributing to this interval satisfy $\tau_1\ge v$ and, by construction, $\tau_{i+1}>4\tau_i$. In estimating the sum $\Lambda_p=\sum_i1/\tau_i$ by a geometric progression we retain the last term. Thus
\[
 \Lambda_p-\frac1{\tau_1}\le\frac14\left(\Lambda_p-\frac1{\tau_k}\right),
 \qquad
 \Lambda_p\le\frac4{3v}-\frac1{3\tau_k}
 \le\frac32\left(\frac1v-\frac1{v+2\tau_k}\right).
\]
The last inequality is equivalent to $(\tau_k-v)^2\ge0$. To see the advantage of the difference of reciprocals, consider the next contributing center $p'>p$. Since $p'-p\ge2\tau_{\max}>2\tau_k$, we have $p'-\xi_*>v+2\tau_k$. Thus the positive term at the next center is smaller than the absolute value of the negative term at the present one. Summing over all contributing centers and multiplying by $b$, we obtain at most $3b/(2v)\le3/2$, with $v$ taken at the first center.

The second summand vanishes for a real mark. For a fixed nonreal mark $\zeta$ we have
\[
 1-\frac{p-x_\zeta}{\tau}=1-\sqrt{1-y_\zeta^2/\tau^2}\le y_\zeta^2/\tau^2 .
\]
At a given center this mark can contribute at only one radius. At the next contributing center $p'>p$ its distance is at least $p'-x_\zeta\ge p'-p>2\tau$. The first radius is at least $y_\zeta$, so the total contribution of the mark is bounded by $\sum_{j\ge0}4^{-j}=4/3$.

Summing over the $k_{\R}-1$ intervals between consecutive real marks and the $k_E-k_{\R}$ nonreal marks, we see that the number of selections in the positive direction does not exceed
$\tfrac32(k_{\R}-1)+\tfrac43(k_E-k_{\R})\le\tfrac32(k_E-1)$.
Reflection in the imaginary axis yields the same estimate for the negative direction.
\end{proof}

\Needspace{5\baselineskip}\subsubsection{The tree of enclosed critical values}\label{sec:tree}

Denote by $\kappa$ the total number of selected radii. On one side of a center, removal of $k$ selected segments leaves at most $k+1$ intervals. Thus at most $\kappa+2k_{\R}$ intervals remain in all. None contains a breakpoint in its interior, whereas any two on the same side of the same center are separated by at least one breakpoint.

Assign each selected height outside $E_{\R}$, together with its selected ovals, to one covering segment or remaining interval. Discard intervals with no assigned height. Since there are only finitely many heights, we can take closures and truncate intervals extending to $0$ or $\infty$ to finite closed intervals $[l,u]$ with $0<l<u$ without losing any assigned height. Apply the preceding constructions with disks and annuli, making a single choice per height wherever the covering overlaps.

We can now fix each $\epsilon(t)$ in \eqref{eq:preserve} so that the closed disk lies in the common neighborhood specified by \eqref{var:disk} or \eqref{eq:margin}. Only now do we take $\nu$ sufficiently large for \eqref{eq:preserve} to hold and for all the prescribed compact subsets of $\mathbb{C}\setminus\Sigma_{\rm lim}$ to avoid $\Sigma_\nu$. The subsequent choice of contours for individual periods cannot exclude any zero counted in \eqref{eq:preserve}.

\Needspace{5\baselineskip}\paragraph*{\textit{Counting the disks.}}
We need a second disk for every remaining interval whose endpoints have ratio greater than four. To count these intervals, we associate with each of them a subset of $E$. The corresponding annuli may overlap, but any two of the subsets are disjoint or one contains the other.

Indeed, for an interval $[l,u]$ with $u/l>4$ choose $2l<R<u/2$ and consider the set
\[
 \mathcal K=\{\zeta\in E:|\zeta-p|<R\}.
\]
Since $(l,u)$ contains no breakpoint, the marks of $\mathcal K$ are at distance less than $R/2$ from $p$ and all other marks are at distance greater than $2R$. Suppose two such sets have a common mark $\zeta_*\in\mathcal K_1\cap\mathcal K_2$ and number them so that their radii satisfy $R'_1\le R'_2$. Then for each $\zeta\in\mathcal K_1$ we have
\[
 |\zeta-p_2|\le|\zeta-p_1|+|p_1-\zeta_*|+|\zeta_*-p_2|
 <R'_1+R'_2/2\le 3R'_2/2 .
\]
Consequently $\mathcal K_1\subseteq\mathcal K_2$.

How often can the same set $\mathcal K$ occur? The direction determines the center once the set is known. For $\sigma=1$ we have $p=\max_{\zeta\in\mathcal K}\Re\zeta$, since $p\in\mathcal K$ and any larger projection would be a real mark less than $2\tau_{\max}$ to its right. For $\sigma=-1$ we take the minimum instead. A breakpoint separates any two intervals on the same side of this center, so the set of enclosed marks increases strictly as we move outwards. Thus each $\mathcal K$ occurs at most once in each direction.

Adjoin to the collection of distinct subsets all singletons and $E$ itself. The members strictly containing a given proper member are totally ordered by inclusion. Taking the least of them as its parent, we obtain a tree with root $E$. The children of any internal vertex partition it, so there are at least two of them. If there are $v$ internal vertices, the tree has $v+k_E-1$ edges and this number is at least $2v$. Thus there are at most $2k_E-1$ vertices. Allowing for both directions, we find at most $4D-2$ intervals requiring a second disk.

We count one disk for each selected segment and each remaining interval, then add the second disks and the disks centered at real marks. By Lemma~\ref{lem:greedy} the total does not exceed
\begin{equation}\label{eq:discnum}
 \kappa+(\kappa+2k_{\R})+(4D-2)+k_{\R}\le13D-8 .
\end{equation}

\Needspace{5\baselineskip}\paragraph*{\textit{Summing the annular estimates.}}
To estimate the sum of the factors $a+2$ in \eqref{eq:rank} we shall use the same tree, now taking account of the multiplicities of the limits. Recall that $a=\min(m,c)$, where $c$ is the number of critical values of $H_\nu$ enclosed by the inner circle of the annulus.

Assign to each real limit one unit of weight for every label tending to it. For a nonreal conjugate pair with $k$ labels tending to each point, assign $k$ units to the upper point and $k$ to its projection onto the real axis. At coincident marks we add the contributions. If all limits are infinite, we assign weight one to the auxiliary mark $0$. In either case the weights are positive integers with sum at most $D$.

Denote by $\varpi(\mathcal K)$ the total weight of the marks in $\mathcal K$. No limit lies on the inner circle. Hence for all sufficiently large $\nu$ the number $c$ is precisely the number of labels whose limits are at distance less than $R_1$ from $p$. By \eqref{eq:empty} all these distances are at most $l$. For every enclosed conjugate pair the upper point belongs to $\mathcal K$, as does its projection, since projection cannot increase the distance to $p$. Conversely, the projection may belong to $\mathcal K$ even when both points lie outside. We conclude that
\[
 c\le\varpi(\mathcal K).
\]
In the example of Figure~\ref{fig:marks} the weights of $0,\ii,2\ii$ are $4,1,1$, respectively. For the gap $(4,100)$ their sum accounts for exactly the six labels enclosed by the inner circle. In contrast, any fixed circle about $0$ of radius less than one eventually encloses only two labels, although the weight at $0$ is four.

The sum of the vertex weights counts the weight of each leaf once for the leaf itself and once for each ancestor. Attach $k$ children of weight one to each leaf of weight $k>1$. This increases the sum and preserves all the original weights. We claim that in a tree with $b$ unit leaves and at least two children at each internal vertex, the sum of all vertex weights, including the leaves, is at most
\[
 \Psi(b)=\frac{b(b+3)}2-1 .
\]
Indeed, if a vertex has at least three children, joining two of them under a new parent immediately below it increases the sum. It suffices, then, to consider binary trees. The induction starts with $\Psi(1)=1$. For a split $b=b'+b''$ at the root, the bounds for the subtrees together with the weight $b$ of the root suffice since
\[
 \Psi(b)-b-\Psi(b')-\Psi(b'')=(b'-1)(b''-1)\ge0 .
\]
Each vertex of the original tree occurs at most once in either direction, and at most $4D-2$ intervals have a middle segment. Summing over these segments and using the bound on the total weight of the leaves, we obtain
\begin{equation}\label{eq:treesum}
 \sum(a+2)\le 2\Psi(D)+2(4D-2)=D^2+11D-6 .
\end{equation}

\Needspace{5\baselineskip}\subsubsection{Completion of the proof}
Each disk and each middle segment requires at most $g+1$ counts. Applying \eqref{var:disk} on the disks and \eqref{eq:rank} on the middle segments, we obtain from \eqref{eq:preserve}, \eqref{eq:discnum} and \eqref{eq:treesum} the estimate
\[
 \sum_{(t,\gamma)\in\mathcal F}\mathfrak z(t,\gamma)
 \le (g+1)\big[(13D-8)P_s+(D^2+11D-6)(b_1+1)\big].
\]
Since the bound is independent of $\mathcal F,H,\omega$, we may take the successive suprema in \eqref{eq:count}. This proves $A(n,N)\le\mathcal B_s(n)$, including the cases in which the degree drops or some critical values escape to infinity.

The contribution of the disks in \eqref{eq:sharp} is only $O(n^{10})$ for $s=0$. Thus the first two terms come entirely from the annuli. Substituting $b_1=6n^6+10n^5+O(n^4)$ and $g+1=(n^2-n+2)/2$, we find
\[
 \mathcal B_0(n)=3n^{12}+2n^{11}+O(n^{10}).
\]
It remains to derive the uniform numerical estimate. For $n\ge4$ we have $D\ge16$ and $m\le D$, so
\[
 \begin{aligned}
  C_0+1&\le 6D^3+2D^2+3D+4\le\tfrac{25}4D^3,
  &8Dm+3&\le\tfrac{33}4D^2,\\
  13D-8&\le\tfrac45D^2,
  &D^2+11D-6&\le\tfrac53D^2 .
 \end{aligned}
\]
To verify the second line, divide both sides of each inequality by $D^2$ and observe that the resulting left-hand sides decrease for $D\ge16$. Substituting these bounds in \eqref{eq:const} and using $n/D\le1/4$, we obtain
\[
 P_s\le\tfrac{31}4D^3+\tfrac{35}4sD^2,\qquad
 b_1+1\le\tfrac{47}4D^3+\tfrac{55}4sD^2 .
\]
Since $g+1\le D/2$, we conclude that
\[
 \begin{aligned}
 \mathcal B_s(n)
 &\le \frac{D^3}{2}\left(\frac45 P_s+\frac53 (b_1+1)\right)\\
 &\le \tfrac{1547}{120} n^{12}+\tfrac{359}{24}s n^{10}
 <13n^{12}+15s n^{10}.
 \end{aligned}
\]
For the two remaining degrees direct evaluation yields
$\mathcal B_s(2)=51\,704+26\,200s$ and
$\mathcal B_s(3)=4\,452\,928+818\,394s$.
Thus $\mathcal B_s(n)<13n^{12}+18n^9(n+1)s$ in all cases. Now $s=0$ for $N\le2n$ and $s\le(N-n)/(n+1)$ otherwise. This proves \eqref{eq:joint} and completes the proof of Theorem~\ref{thm:main}.

\Needspace{8\baselineskip}
\section*{Declaration on the use of generative AI}
ChatGPT 6.3 (Astra) was used to explore and refine parts of the proofs, check intermediate calculations and identify possible gaps in the arguments. The authors checked all mathematical arguments and take responsibility for the mathematical claims and their presentation.

\Needspace{12\baselineskip}

\end{document}